\documentclass[11pt,letterpaper]{article}
\usepackage[T1]{fontenc}
\usepackage{lmodern}
\ifdefined\pdfglyphtounicode
  \IfFileExists{glyphtounicode-cmex.tex}{\input{glyphtounicode-cmex.tex}}{}
\fi
\usepackage{amsmath,amssymb,amsthm}
\usepackage[letterpaper,margin=1.02in,top=0.98in,bottom=0.98in]{geometry}
\usepackage[final]{microtype}
\usepackage{needspace}
\usepackage[hidelinks]{hyperref}

\hypersetup{
  pdftitle={Sharp reverse space-time estimates and resonance subtraction for three-dimensional Schrodinger operators},
  pdfauthor={Bowen An and Wenjuan Li}
}
\numberwithin{equation}{section}
\newtheorem{theorem}{Theorem}[section]
\newtheorem{corollary}{Corollary}[section]
\newtheorem{lemma}{Lemma}[section]
\newtheorem{proposition}{Proposition}[section]
\theoremstyle{definition}
\newtheorem{definition}{Definition}[section]
\theoremstyle{remark}
\newtheorem{remark}{Remark}[section]
\newcommand{\R}{\mathbb R}
\newcommand{\Sph}{\mathbb S^2}
\newcommand{\Pac}{P_{\mathrm{ac}}}
\newcommand{\FV}{\mathcal F_V}
\newcommand{\ip}[2]{\langle #1,#2\rangle}
\newcommand{\br}[1]{\langle #1\rangle}
\allowdisplaybreaks[2]
\makeatletter
\renewcommand\section{\@startsection{section}{1}{\z@}%
  {-3.0ex \@plus -0.8ex \@minus -0.2ex}{1.25ex \@plus 0.2ex}%
  {\normalfont\large\bfseries}}
\renewcommand\subsection{\@startsection{subsection}{2}{\z@}%
  {-2.5ex \@plus -0.6ex \@minus -0.2ex}{1.05ex \@plus 0.2ex}%
  {\normalfont\normalsize\bfseries}}
\renewcommand\subparagraph{\@startsection{subparagraph}{5}{\z@}%
  {1.6ex \@plus 0.3ex \@minus 0.2ex}{-0.65em}%
  {\normalfont\normalsize\bfseries}}
\renewcommand{\@seccntformat}[1]{\csname the#1\endcsname.\enspace}
\makeatother

\begin{document}
\thispagestyle{empty}
\renewcommand{\thefootnote}{\fnsymbol{footnote}}
\begin{center}
{\Large\bfseries Sharp reverse space--time estimates and resonance subtraction\\[2pt]
for three-dimensional Schr\"odinger operators\par}
\vspace{1.2em}
{\large Bowen An\footnote{Corresponding author. Email
\texttt{anbowen@mail.nwpu.edu.cn}.}\textsuperscript{1}
and Wenjuan Li\textsuperscript{1}\par}
\vspace{0.55em}
{\small
\textsuperscript{1}School of Mathematics and Statistics, Northwestern
Polytechnical University, Xi'an 710072, China}
\end{center}
\renewcommand{\thefootnote}{\arabic{footnote}}

\begin{abstract}
We study global reverse space--time estimates for
$H=-\Delta+V$ in $\R^3$, where $V$ is real-valued and
measurable, $|V(x)|\lesssim\br{x}^{-\delta}$ for some
$\delta>3$, and zero is a resonance but not an eigenvalue.
For each fixed potential in this class, we prove that
\[
 \|e^{-itH}\Pac(H)f\|_{L_x^pL_t^q}
 \lesssim\|f\|_{H^s},
 \qquad 3<p<\infty,\quad 2\le q<\infty,\quad s\ge0,
\]
holds if and only if
\[
 q\ge4,\qquad
 \frac4p+\frac1q\le\frac32,\qquad
 s\ge\frac32-\frac3p-\frac2q.
\]
We separate the resonance contribution as
$\psi(x)\Lambda_f(t)$, determined by the low-energy spherical
mean of the distorted Fourier transform.
Subtracting this term recovers the free inhomogeneous range
within these values of $p$ and $q$, including the
$L_x^6L_t^2$ estimate for every $L^2$ datum.
We also characterize the data for which the uncorrected
endpoint estimate holds.
For $f\in L^1\cap L^2$, the condition is $\int\psi f=0$.
When cancellation fails, we determine the exact coefficient
of the $\sqrt{\log T}$ growth of the endpoint norm on
$1<t<T$ as $T\to\infty$.
The proofs use angular estimates for the scattered generalized
eigenfunctions, which also give a weighted comparison with the
free evolution and applications to local maximal estimates
and pointwise convergence.
\end{abstract}

\section{Introduction and main results}

Consider the three-dimensional Schr\"odinger equation
\begin{equation}\label{eq:schrodinger}
 i\partial_t u(x,t)=Hu(x,t),\qquad
 (x,t)\in\R^3\times\R,\qquad u(x,0)=f(x),
\end{equation}
with $H=-\Delta+V$.
The potential $V$ is a real-valued measurable function with suitable
decay such that $H$ is self-adjoint on $L^2(\mathbb R^3)$.
By Stone's theorem, $H$ generates a unitary group $e^{-itH}$.
The solution of \eqref{eq:schrodinger} is given by
\[
 u(x,t)=e^{-itH}f.
\]
Let $\Pac(H)$ be the orthogonal projection onto the absolutely
continuous subspace of $H$.
We study the global estimate
\begin{equation}\label{eq:target}
 \|e^{-itH}\Pac(H)f\|_{L_x^pL_t^q}
 \lesssim \|f\|_{H^s},
\end{equation}
in which the time norm is taken at each $x$ before integrating
in space.
In the free case $V=0$, the usual Strichartz estimates place
the time norm outside the spatial norm \cite{KeelTao}.

To see the scaling of \eqref{eq:target}, take
$f_\lambda(x)=\lambda^{3/2}f(\lambda x)$.
The corresponding solution is
$\lambda^{3/2}u(\lambda x,\lambda^2t)$ for the free equation, so
its $L_x^pL_t^q$ norm scales by $\lambda^{s_{p,q}}$, where
\begin{equation}\label{eq:critical}
 s_{p,q}=\frac32-\frac3p-\frac2q.
\end{equation}
This is the Sobolev exponent in the free reverse mixed-norm estimate
of \cite[Section 1]{LeeRogersVargas}.
The reversed order of integration also appears in work on
Schr\"odinger maximal estimates \cite{RogersVillarroya} and in the
connection between mixed norms and adjoint restriction
\cite{LeeRogersSeeger}.
We ask whether the free Sobolev exponent still suffices for
\eqref{eq:target} and which time exponents $q$ are admissible
when zero is a resonance of $H$.

The effect of a zero-energy resonance on the evolution has been
studied through resolvent expansions and time-decay estimates.
Jensen and Kato \cite{JensenKato} obtained low-energy resolvent
expansions and the corresponding time asymptotics in weighted
$L^2$ spaces.
Erdo\u{g}an and Schlag \cite{ErdoganSchlag} separated a
time-dependent rank-one term of order $t^{-1/2}$, leaving a
remainder with $t^{-3/2}$ decay from $L^1$ to $L^\infty$.
Related dispersive estimates were obtained by Yajima \cite{Yajima}.
In particular, under $\langle x\rangle^2V\in L^{3/2,1}$,
Beceanu \cite[Proposition 1.1]{Beceanu} established such a
decomposition when zero is a resonance but not an eigenvalue.

These results describe the slower time decay caused by the
resonance for initial data in integrable or weighted spaces.
They do not directly give \eqref{eq:target}, where the initial
data are measured only in $H^s$.
Indeed, Sobolev regularity does not ensure the spatial
integrability or decay required in those estimates.
Moreover, the global time norm in \eqref{eq:target} must be
bounded uniformly over all initial data in $H^s$, including data whose
spectral support concentrates arbitrarily close to zero.
Increasing $s$ sharpens high-frequency control,
but does not by itself improve the behavior near zero.
Thus the admissible time exponents cannot be determined solely
from the $t^{-1/2}$ decay of the resonance contribution.

The low-energy expansion of the generalized eigenfunctions provides
a natural way to examine this obstruction.
When zero is a resonance rather than an eigenvalue,
Dell'Antonio and Panati \cite[Proposition 3.8]{DellAntonioPanati}
obtain an expansion whose singular part is of order $k^{-1}$
in the spectral frequency $k$ and has the resonance function
as its spatial factor.
Since the leading term is independent of the incident direction,
its contribution to the evolution depends only
on the spherical mean of the distorted Fourier transform of
the initial data.
This suggests separating a term of the form
\[
 \psi(x)\Lambda_f(t),
\]
where $\psi$ is a resonance function and $\Lambda_f$ is determined
by the low-energy spectral data.
The central questions are then whether this term accounts for the
additional restriction on $q$, and whether its subtraction
recovers the estimates available for the free evolution.

In this paper, we answer these questions for real-valued
measurable potentials satisfying
\[
 |V(x)|\lesssim \langle x\rangle^{-\delta},
 \qquad \delta>3,
\]
assuming that zero is a resonance but not an eigenvalue.
We assume neither differentiability nor radial symmetry of $V$.
For $3<p<\infty$, $2\le q<\infty$, and $s\ge0$, we determine
the necessary and sufficient conditions for \eqref{eq:target}.
The resonance imposes the additional restriction $q\ge4$,
and the other exponent and regularity conditions match the free case.
This restriction holds for each fixed potential in the stated
class and cannot be removed by increasing $s$.

We then define $\Lambda_f$ explicitly and prove that subtracting
$\psi(x)\Lambda_f(t)$ recovers the full free inhomogeneous range for these $p$ and $q$.
In particular, for every $f\in L^2$,
\[
 \big\|e^{-itH}\Pac(H)f-\psi(x)\Lambda_f(t)\big\|_{L_x^6L_t^2}
 \lesssim \|f\|_{L^2}.
\]
For an individual $L^2$ datum, we characterize the validity of
the uncorrected endpoint estimate in terms of its low-energy
spectral data.

To see what this condition means for integrable initial data,
we return to the expansion of the generalized eigenfunctions.
While Dell'Antonio and Panati control the remainder in a
weighted Sobolev space, we obtain a bound uniform in $x$ and
in the incident direction $\omega$ under the assumptions above
(Lemma~\ref{lem:low-profile}).
This allows us to integrate the expansion against $f\in L^1\cap L^2$
without any further moment assumption. The spectral condition
then reduces to
\[
 \int_{\mathbb R^3}\psi(x)f(x)\,dx=0.
\]
When this cancellation fails, we determine the coefficient of
the $\sqrt{\log T}$ growth of the endpoint norm on $1<t<T$.

The arguments rest on angular estimates for the scattered
generalized eigenfunctions.
Write
\[
 \varphi(x,\xi)=e^{ix\cdot\xi}+v(x,\xi).
\]
Under the assumptions above, we prove
\begin{equation}\label{eq:intro-angular-decay}
 \|v(x,k\,\cdot)\|_{L^2(\mathbb S^2)}
 \lesssim_V \langle x\rangle^{-1}k^{-1},
 \qquad x\in\mathbb R^3,\quad k>0.
\end{equation}
This estimate retains the $k^{-1}$ singularity at zero
and allows us to pair the scattered part directly with
$L^2$ data on each sphere.
For the spherical operator
\[
 T_kh(x)=\int_{\mathbb S^2}v(x,k\omega)h(\omega)\,d\omega,
\]
we have the weighted bound
\begin{equation}\label{eq:intro-weighted-sphere}
 \|\langle \cdot\rangle^{-1}T_kh\|_{L^2}
 \lesssim_V
 \begin{cases}
  k^{-1}\|h\|_{L^2(\mathbb S^2)}, & 0<k\le1,\\
  k^{-2}\|h\|_{L^2(\mathbb S^2)}, & k>1.
 \end{cases}
\end{equation}
The faster decay at high frequencies comes from
combining the dual spherical trace bound with the weighted
free resolvent bound.
Neither \eqref{eq:intro-angular-decay} nor
\eqref{eq:intro-weighted-sphere} requires any angular regularity
of the spectral data.

The weighted bound also gives a comparison with the free
evolution that is uniform in time.
Let $\FV$ denote the distorted Fourier transform and put
$g=\mathcal F^{-1}\FV f$.
We obtain
\begin{equation}\label{eq:intro-maximal-comparison}
 \left\|
 \langle \cdot\rangle^{-1}
 \sup_{t\in\mathbb R}
 \left|
 e^{-itH}\Pac(H)f-e^{it\Delta}g
 \right|
 \right\|_{L^2}
 \lesssim_V \|f\|_{L^2}.
\end{equation}
Here we represent the difference by the scattered integral
in \eqref{eq:M2-intro}.
By \eqref{eq:intro-weighted-sphere}, this integral converges
absolutely for almost every $x$, with a bound independent of $t$.
Once we take absolute values inside the integral, the same
argument applies to any uniformly bounded family of radial
spectral multipliers.
In Section~\ref{subsec:framework} we use this observation to
transfer local $L^2$ maximal estimates and almost everywhere
convergence from the free evolution to the perturbed one.
We also discuss the half-wave and Klein--Gordon propagators
and spectral approximation.

\subsection{Main results}

Throughout this paper, we impose the following assumption.

\medskip
\noindent\textbf{Assumption A.}\quad
$V$ is real-valued and measurable on $\R^3$, and there exist constants
$C_V>0$ and $\delta>3$ such that
\begin{equation}\label{eq:decay}
 |V(x)|\le C_V\br{x}^{-\delta}.
\end{equation}
Zero is a resonance of $H=-\Delta+V$ and is not an $L^2$ eigenvalue.
Here a zero-energy resonance means a nonzero distributional solution
$\psi$ of $H\psi=0$ such that
\[
 \br{x}^{-\sigma}\psi\in L^2
 \quad\text{for every }\sigma>1/2,\qquad
 \psi\notin L^2.
\]
\smallskip

\noindent
Condition \eqref{eq:decay} requires only decay of $V$ and allows
discontinuous short-range potentials.

\begin{theorem}\label{thm:main}
Let $H=-\Delta+V$ satisfy Assumption A. Let
$3<p<\infty$, $2\le q<\infty$, and $s\ge0$.
Then \eqref{eq:target} holds for all $f\in H^s$ if and only if
\begin{equation}\label{eq:range}
 q\ge4,\qquad \frac4p+\frac1q\le\frac32,
 \qquad s\ge s_{p,q}.
\end{equation}
The implicit constant may depend on $V,p,q,s$. The necessary
conditions hold for each fixed potential satisfying Assumption A.
\end{theorem}

\begin{remark}\label{rem:main-contribution}
In Theorem~\ref{thm:main}, the condition $q\ge4$ is an additional
restriction caused by spectral concentration near the zero-energy
resonance.
It holds for each fixed potential satisfying Assumption A and cannot
be removed by increasing $s$.
The remaining conditions,
\[
 \frac4p+\frac1q\le\frac32,
 \qquad s\ge s_{p,q},
\]
are inherited from the free evolution.
Their necessity in the perturbed setting follows by translating the
initial data to spatial infinity.

For $16/5\le p<\infty$, the condition $4/p+1/q\le3/2$ follows
from $q\ge4$.
Thus, in this range of $p$, the estimate holds precisely when
$q\ge4$ and $s\ge s_{p,q}$.
In particular, at $p=6$, Theorem~\ref{thm:main} gives
\[
 \|e^{-itH}\Pac(H)f\|_{L_x^6L_t^4}
 \lesssim \|f\|_{H^{1/2}}.
\]
The corresponding estimate with $L_t^2$ fails for every $s\ge0$.
Hence additional Sobolev regularity does not restore the $L^2$
time integrability at this endpoint.
\end{remark}

For the free evolution, the endpoint estimate
\[
 \|e^{it\Delta}g\|_{L_x^6L_t^2}
 \lesssim \|g\|_{L^2}
\]
holds without any loss of derivatives.
We therefore ask whether this estimate can be recovered after
subtracting the low-energy contribution of the resonance.
More generally, we seek to determine whether the same subtraction
recovers the free range of exponents in \eqref{eq:target}.

To define the resonance term, let $\FV$ denote the distorted Fourier
transform introduced in Section~2.
As in Lemma~\ref{lem:zero}, choose a real resonance function
$\psi$ normalized by
$\int_{\R^3}|V(x)|\,|\psi(x)|^2\,dx=1$, and put
\[
 \mu=\int_{\R^3}V(x)\psi(x)\,dx.
\]
By Lemma~\ref{lem:zero}, $\mu\ne0$ and
$|\psi(x)|\lesssim\br{x}^{-1}$.
Fix $\chi\in C_c^\infty([0,\infty))$ such that $0\le\chi\le1$,
$\chi(k)=1$ for $0\le k\le1/2$, and $\chi(k)=0$ for $k\ge1$.
For $f\in L^2$, set
\begin{equation}\label{eq:angular-mean}
 a_f(k)=\int_{\Sph}(\FV f)(k\omega)\,d\omega,
 \qquad\text{for a.e. }k>0,
\end{equation}
and define
\begin{equation}\label{eq:lambda}
 \Lambda_f(t)
 =(2\pi)^{-3/2}\frac{4\pi}{i\mu}
 \int_0^\infty e^{-itk^2}\chi(k)k\,a_f(k)\,dk.
\end{equation}
The integral in \eqref{eq:lambda} is absolutely convergent for
every $f\in L^2$ by the Cauchy--Schwarz inequality and the $L^2$
boundedness of $\FV$.
The term $\psi(x)\Lambda_f(t)$ therefore depends only on the
low-energy spherical mean of $\FV f$.
Replacing $\psi$ by $c\psi$, $c\in\R\setminus\{0\}$,
multiplies $\mu$ by $c$ and $\Lambda_f$ by $c^{-1}$.
Thus the product $\psi\Lambda_f$ is independent of the choice
of normalization. In estimates for $\Lambda_f$ alone we use
the normalization fixed above.
The following theorem shows that subtracting this term recovers
the free range, including the $L_x^6L_t^2$ endpoint.

\begin{theorem}\label{thm:endpoint}
Let $H=-\Delta+V$ satisfy Assumption A. Let $3<p<\infty$,
$2\le q<\infty$, and $s\ge0$. Then
\begin{equation}\label{eq:corrected-general}
 \big\|e^{-itH}\Pac(H)f-\psi(x)\Lambda_f(t)\big\|_{L_x^pL_t^q}
 \lesssim_{V,\chi,p,q,s}\|f\|_{H^s}
\end{equation}
holds for all $f\in H^s$ if and only if
\begin{equation}\label{eq:corrected-range}
 \frac4p+\frac1q\le\frac32,\qquad 0\le s_{p,q}\le s.
\end{equation}
In particular, for every $f\in L^2(\R^3)$,
\begin{equation}\label{eq:endpoint}
 \big\|e^{-itH}\Pac(H)f-\psi(x)\Lambda_f(t)\big\|_{L_x^6L_t^2}
 \lesssim_{V,\chi}\|f\|_{L^2}.
\end{equation}
Moreover,
\begin{equation}\label{eq:criterion}
 e^{-itH}\Pac(H)f\in L_x^6L_t^2
 \quad\Longleftrightarrow\quad
 \int_0^1 k\,|a_f(k)|^2\,dk<\infty.
\end{equation}
\end{theorem}

\begin{remark}\label{rem:endpoint-contribution}
Subtracting $\psi\Lambda_f$ recovers the full range of the free
inhomogeneous estimate within $3<p<\infty$ and $2\le q<\infty$.
In particular, the corrected $L_x^6L_t^2$ estimate holds for every
$L^2$ datum without any loss of derivatives.
The condition \eqref{eq:criterion} determines exactly when the
resonance term itself belongs to $L_x^6L_t^2$, so that no
subtraction is needed.

Indeed, we have
\[
 \int_0^\infty k^2|a_f(k)|^2\,dk
 \le 4\pi\|f\|_{L^2}^2,
 \qquad
 \|\Lambda_f\|_{L_t^2}^2
 =\frac{2}{|\mu|^2}
 \int_0^\infty k|\chi(k)a_f(k)|^2\,dk,
\]
where the second identity holds whenever either side is finite.
The first bound follows from the Cauchy--Schwarz inequality on
$\Sph$ and the $L^2$ boundedness of $\FV$.
The second follows from Plancherel's theorem in time after the
change of variables $E=k^2$.
Thus the $L^2$ norm of the data controls $a_f$ with the radial
weight $k^2$, while the uncorrected endpoint requires the stronger
weight $k$ near zero.
This additional requirement concerns only the constant spherical
harmonic of $\FV f$, even when $V$ is not radial.

The spatial factor $\psi$ is the same for all initial data.
Moreover, for a datum failing \eqref{eq:criterion}, any correction
of the form $w(x)c(t)$ that leaves a remainder in $L_x^6L_t^2$
must have $w$ proportional to $\psi$; see
Remark~\ref{rem:unique-profile}.
The restriction $p>3$ for this choice of correction is discussed
in Remark~\ref{rem:corrected-p3}.
\end{remark}

For initial data in $L^1\cap L^2$, the spectral condition
\eqref{eq:criterion} can be expressed as a cancellation condition
against the resonance function.
The following corollary gives this formulation and determines
the growth of the endpoint norm when the cancellation fails.

\begin{corollary}\label{cor:cancellation}
Let $H$ satisfy Assumption A, let $f\in L^1\cap L^2$, and put
$m(f)=\int_{\R^3}\psi(x)f(x)\,dx$. Then
\begin{equation}\label{eq:physical-criterion}
 e^{-itH}\Pac(H)f\in L_x^6L_t^2
 \quad\Longleftrightarrow\quad m(f)=0.
\end{equation}
If $m(f)=0$, then
\begin{equation}\label{eq:physical-bound}
 \|e^{-itH}\Pac(H)f\|_{L_x^6L_t^2}
 \lesssim_{V,\chi}\|f\|_{L^1}+\|f\|_{L^2}.
\end{equation}
For every $T\ge2$, we also have
\begin{equation}\label{eq:log-growth}
 \left|
 \|e^{-itH}\Pac(H)f\|_{L_x^6L_t^2(1,T)}
 -\frac{4\sqrt\pi}{|\mu|^2}|m(f)|\,\|\psi\|_{L^6}\sqrt{\log T}
 \right|
 \lesssim_{V,\chi}\|f\|_{L^1}+\|f\|_{L^2}.
\end{equation}
\end{corollary}

\begin{remark}
The cancellation condition in \eqref{eq:physical-criterion}
is meaningful on $L^1\cap L^2$, since $\psi$ is bounded.
For general $L^2$ data, Theorem~\ref{thm:endpoint} provides
the criterion through $a_f$ without requiring this pairing.
Since $\psi\ne0$, there exists $f\in C_c^\infty$ with
$m(f)\ne0$. For this single datum, the endpoint norm diverges
as $\sqrt{\log T}$, although $f$ belongs to every $H^s$.
The coefficient in \eqref{eq:log-growth} is independent of the
normalization of $\psi$, since $|m(f)|\,\|\psi\|_{L^6}$ and
$|\mu|^2$ scale by the same factor.
The asymptotic formula concerns the mixed norm.
Its proof uses an $L_t^2$ remainder and does not require
pointwise time decay of the full remainder.
\end{remark}
\subsection*{Notation}

Throughout this paper, we write $A\lesssim B$ if $A\le CB$
for a constant $C>0$ independent of the variables and functions
being estimated. We write $A\sim B$ if $A\lesssim B$ and
$B\lesssim A$. The implicit constants may change from line to
line and may depend on the fixed potential and the exponents.
Additional dependence is indicated by subscripts when needed.
We set $\langle x\rangle=(1+|x|^2)^{1/2}$ and use the same
convention for frequency variables.

Unless otherwise specified, spatial function spaces are taken
over $\mathbb R^3$. Norms are written with their function spaces
as subscripts. For $\sigma\in\mathbb R$, we define
\[
 L^2_\sigma
 =\{f:\langle x\rangle^\sigma f\in L^2(\mathbb R^3)\},
 \qquad
 \|f\|_{L^2_\sigma}
 =\|\langle x\rangle^\sigma f\|_{L^2}.
\]
For an interval $I\subset\mathbb R$ and $1\le p,q<\infty$,
we use the mixed norm
\[
 \|u\|_{L_x^pL_t^q(I)}
 =
 \left(
 \int_{\mathbb R^3}
 \left(\int_I |u(x,t)|^q\,dt\right)^{p/q}dx
 \right)^{1/p}.
\]
When $I=\mathbb R$, we omit $I$. The usual essential supremum
is used when an exponent is infinite.

We equip $\mathbb S^2$ with surface measure $d\omega$, so that
$\int_{\mathbb S^2}d\omega=4\pi$. In polar coordinates, we write
$\xi=k\omega$, where $k=|\xi|>0$ and $\omega\in\mathbb S^2$,
and hence $d\xi=k^2\,dk\,d\omega$.
The $L^2$ inner product is linear in the first argument,
\[
 \langle f,g\rangle=\int f\,\overline g,
\]
where the integral is taken over the underlying space.
We denote by $\mathcal B(X,Y)$ the space of bounded linear
operators from $X$ to $Y$ and write
$\mathcal B(X)=\mathcal B(X,X)$.
We also write $C_0=C_0(\mathbb R^3)$ for the continuous
functions vanishing at spatial infinity.

Our spatial and temporal Fourier transforms are defined by
\[
 \begin{aligned}
 \widehat f(\xi)=\mathcal Ff(\xi)
 &=(2\pi)^{-3/2}
   \int_{\mathbb R^3}e^{-ix\cdot\xi}f(x)\,dx,\\
 \mathcal F_tu(\tau)
 &=(2\pi)^{-1/2}
   \int_{\mathbb R}e^{-it\tau}u(t)\,dt.
 \end{aligned}
\]
The inverse transforms use the opposite signs in the phases.
We use the Sobolev norms
\[
 \|f\|_{H^s}
 =\|\langle\xi\rangle^s\widehat f(\xi)\|_{L_\xi^2},
 \qquad
 \|f\|_{\dot H^s}
 =\||\xi|^s\widehat f(\xi)\|_{L_\xi^2}.
\]
The operator $|D_t|^\alpha$ is the Fourier multiplier in time
defined by
\[
 \mathcal F_t(|D_t|^\alpha u)(\tau)
 =|\tau|^\alpha\mathcal F_tu(\tau).
\]

We write $L^2_{\mathrm{ac}}$ for the absolutely continuous
spectral subspace of $H$ and $L^2_b$ for the closed span of
its eigenfunctions. Their orthogonal projections are denoted
by $P_{\mathrm{ac}}(H)$ and $P_b(H)$, respectively.
The distorted Fourier transform $\mathcal F_V$, introduced
in Section~\ref{sec:distorted}, is extended to all of $L^2$ by
\[
 \mathcal F_Vf=\mathcal F_VP_{\mathrm{ac}}(H)f.
\]

\subsection{The decomposition of the evolution}
\label{subsec:decomposition}

The stationary spectral representation recalled in Section~2
allows us to separate the free and scattered contributions to
the evolution.
Put
\[
 g=\mathcal F^{-1}\FV f,
 \qquad F_k(\omega)=(\FV f)(k\omega).
\]
Then we decompose the Schr\"odinger propagator as
\begin{equation}\label{eq:intro-decomposition}
\begin{aligned}
 e^{-itH}\Pac(H)f
 =M_1(t)f+M_2(t)f,
\end{aligned}
\end{equation}
where
\begin{align}
    M_1(t)f(x)
 &=e^{it\Delta}g(x),\\
 \label{eq:M2-intro}
 M_2(t)f(x)
 &=(2\pi)^{-3/2}\int_0^\infty
 e^{-itk^2}k^2T_kF_k(x)\,dk.
\end{align}
The integrals are first taken with annular spectral truncations.
The estimates below justify their extension to the initial data
in the main theorems.

For the free term $M_1$, the Sobolev norm comparison in
Section~2.3 allows us to apply the free reverse mixed-norm estimate.
For the scattered term $M_2$, time Sobolev embedding, Plancherel's
theorem, and \eqref{eq:intro-angular-decay} give
\[
 \|M_2(\cdot)f(x)\|_{L_t^q}^2
 \lesssim_V
 \langle x\rangle^{-2}
 \int_0^\infty
 k^{1-4/q}\|F_k\|_{L^2(\mathbb S^2)}^2\,k^2\,dk,
 \qquad 2<q<\infty.
\]
The low-frequency weight is bounded precisely when $q\ge4$.
In this range, the high-frequency part requires $1/2-2/q$
derivatives, and
\[
 s_{p,q}-\left(\frac12-\frac2q\right)
 =1-\frac3p>0,
 \qquad p>3.
\]
Since $\langle x\rangle^{-1}\in L^p$ for $p>3$, the scattered
term is therefore controlled at the regularity required by the
free estimate.
This proves sufficiency in Theorem~\ref{thm:main}.
For necessity, low-energy spectral concentration detects the
restriction $q\ge4$.
An additional truncation in the ordinary Fourier variables makes
this argument applicable in every fixed $H^s$.
Translation of the initial data to spatial infinity gives the
remaining free necessary conditions.

To prove Theorem~1.2, we retain the leading resonance term in
the low-energy expansion.
Lemma~\ref{lem:low-profile} gives
\begin{equation}\label{eq:intro-resonance-expansion}
 v(x,k\omega)
 =\frac{4\pi}{i\mu k}\psi(x)+O_V(1),
 \qquad k\downarrow0,
\end{equation}
uniformly in $x$ and $\omega$.
In the Schur complement calculation, the finite first moment
of $V\psi$ controls the second-order remainder in the scalar
denominator.
This yields the bounded remainder under Assumption A.

With the cutoff $\chi$ used in the definition of $\Lambda_f$, set
\[
 B_kh(x)
 =T_kh(x)
 -\frac{4\pi\chi(k)}{i\mu k}\psi(x)
 \int_{\mathbb S^2}h(\omega)\,d\omega.
\]
The corresponding radial integral is exactly
$M_2(t)f-\psi\Lambda_f(t)$.
Combining \eqref{eq:intro-resonance-expansion} with
\eqref{eq:intro-angular-decay} and the decay of $\psi$, we obtain
\[
 |B_kh(x)|
 \lesssim_{V,\chi}
 \min\{1,(k\langle x\rangle)^{-1}\}
 \|h\|_{L^2(\mathbb S^2)},
 \qquad 0<k\le1.
\]
Splitting space at $|x|=k^{-1}$ consequently gives
\[
 \|B_kh\|_{L^p}
 \lesssim_{V,\chi,p}
 k^{-3/p}\|h\|_{L^2(\mathbb S^2)},
 \qquad 0<k\le1,\quad p>3.
\]
For $k\ge1$, the correction vanishes and
\eqref{eq:intro-angular-decay} controls $B_k=T_k$.
Time Sobolev embedding and Plancherel's theorem now yield, for
the exponents in Theorem~1.2,
\[
 \|M_2f-\psi\Lambda_f\|_{L_x^pL_t^q}^2
 \lesssim_{V,\chi,p,q}
 \int_0^\infty
 k^{2s_{p,q}}\|F_k\|_{L^2(\mathbb S^2)}^2\,k^2\,dk.
\]
Together with the free estimate for $M_1$, this proves sufficiency
throughout the stated free range.

At $(p,q)=(6,2)$, the radial weight on the right is exactly
the spectral measure $k^2\,dk$, giving the corrected estimate
with $L^2$ initial data.
Applying time Plancherel to $\Lambda_f$ instead gives the weight
$k\,dk$, which determines the criterion for the uncorrected endpoint.
For $L^1\cap L^2$ data, the uniform low-energy expansion converts
this criterion into cancellation against $\psi$.
The Fresnel integral then identifies the leading time dependence
and the coefficient of the logarithmic growth, as proved in
Section~5.
\subsection{Further applications of the spectral framework}
\label{subsec:framework}

In estimating the scattered term in \eqref{eq:M2-intro},
we can also take absolute values before integrating in $k$.
Indeed, the extra power of $k^{-1}$ at high frequencies in
\eqref{eq:intro-weighted-sphere} gives
\begin{equation}\label{eq:framework-majorant}
 \left\|
 \int_0^\infty k^2|T_kF_k(x)|\,dk
 \right\|_{L^2_{-1}}
 \lesssim_V \|f\|_{L^2}.
\end{equation}
We prove this bound at the end of Section~\ref{subsec:eigenfunction-decay}.

Let $X_f$ be the set of full measure on which the integral in
\eqref{eq:framework-majorant} is finite.
For $x\in X_f$ we may replace $e^{-itk^2}$ in \eqref{eq:M2-intro}
by any bounded measurable function $m$ of $k$.
The spectral representation then gives
\begin{equation}\label{eq:framework-multiplier}
\begin{aligned}
 m(\sqrt H)\Pac(H)f(x)
 &=m(|D|)g(x)\\
 &\quad +(2\pi)^{-3/2}
 \int_0^\infty m(k)k^2T_kF_k(x)\,dk,
\end{aligned}
\end{equation}
where $g=\mathcal F^{-1}\FV f$, $m(\sqrt H)$ acts on the
absolutely continuous subspace, and $m(|D|)$ is the free Fourier
multiplier with symbol $m(|\xi|)$.
For each fixed $m$, \eqref{eq:framework-multiplier} holds
in $L^2$. The advantage of \eqref{eq:framework-majorant}
is that the scattered integral converges absolutely on the
same set $X_f$ for all bounded $m$.

In particular, for every $x\in X_f$, the integral
in \eqref{eq:M2-intro} defines $M_2(t)f(x)$ for all $t\in\R$
and depends continuously on $t$ by dominated convergence.
We use this integral to represent the difference in
\eqref{eq:intro-maximal-comparison}.
Taking the supremum in $t$ now gives
\eqref{eq:intro-maximal-comparison} directly from
\eqref{eq:framework-majorant}.

For local maximal estimates, we represent $e^{-itH}\Pac(H)f$
by adding $M_2(t)f$ to the representative of $e^{it\Delta}g$
used in the free estimate. It follows that for every ball
$B\subset\R^3$,
\begin{equation}\label{eq:framework-maximal-transfer}
 \left\|
 \sup_{0<t<1}|e^{-itH}\Pac(H)f|
 \right\|_{L^2(B)}
 \le
 \left\|
 \sup_{0<t<1}|e^{it\Delta}g|
 \right\|_{L^2(B)}
 +C_{B,V}\|f\|_{L^2}.
\end{equation}
Thus a free estimate with $H^s$ data carries over to the
perturbed evolution whenever $0\le s\le2$, since
$\|g\|_{H^s}\lesssim_V\|f\|_{H^s}$ by \eqref{eq:norm-compare}.

To identify the pointwise limit, take $m=1$ in
\eqref{eq:framework-multiplier}. Then
\[
 M_2(0)f(x)=\Pac(H)f(x)-g(x)
 \qquad\text{for a.e. }x.
\]
If $e^{it\Delta}g(x)\to g(x)$ almost everywhere as $t\to0$,
the continuity of $M_2(t)f(x)$ at $t=0$ gives
$e^{-itH}\Pac(H)f(x)\to\Pac(H)f(x)$ almost everywhere.
Adding the finite sum of bound states gives the limit $f(x)$
for the full evolution.

The same argument applies to $m_t(k)=e^{-itk}$ and
$m_t(k)=e^{-it\sqrt{1+k^2}}$.
Thus local maximal estimates and almost everywhere convergence
for the free half-wave and Klein--Gordon propagators carry over
to the corresponding perturbed propagators on the absolutely
continuous subspace for $0\le s\le2$.

For spectral approximation, take $m_R(k)=\mathbf 1_{[0,R]}(k)$.
The free term in \eqref{eq:framework-multiplier} is the spherical
Fourier truncation of $g$. As $R\to\infty$, the scattered
integral converges almost everywhere to $\Pac(H)f-g$ by
dominated convergence.
The same holds for any uniformly bounded family of smooth
cutoffs $m_R$ tending to one almost everywhere in $k$.
In either case, almost everywhere convergence of $m_R(|D|)g$
to $g$ implies that of $m_R(\sqrt H)\Pac(H)f$ to $\Pac(H)f$.
The corresponding local $L^2$ maximal estimates transfer
as in \eqref{eq:framework-maximal-transfer}.

\section{Preliminaries}

We recall the outgoing generalized eigenfunctions and distorted
Fourier transform, then introduce the associated Sobolev spaces
and the free estimates used below.

\subsection{Existence of generalized eigenfunctions}

The generalized eigenfunction $\varphi(x,\xi)$ is a bounded solution of
\begin{equation}\label{eq:eigenfunction-equation}
 -\Delta\varphi+V\varphi=|\xi|^2\varphi,
 \qquad \xi\in\R^3\setminus\{0\},
\end{equation}
which we decompose into an incident plane wave and a scattered part as
\begin{equation}\label{eq:eigenfunction-decomposition}
 \varphi(x,\xi)=e^{ix\cdot\xi}+v(x,\xi).
\end{equation}
The outgoing scattered part satisfies the radiation condition
\[
 v(x,\xi)=O(|x|^{-1}),\qquad
 |x|\left(\frac{\partial v(x,\xi)}{\partial|x|}
                   -i|\xi|v(x,\xi)\right)\longrightarrow0
 \quad\text{as }|x|\to\infty.
\]
Here $\xi$ is the wave vector, and the constants in this condition
may depend on $\xi$.

Substituting \eqref{eq:eigenfunction-decomposition} into
\eqref{eq:eigenfunction-equation} gives
\[
 (-\Delta-|\xi|^2)v(x,\xi)=-V(x)\varphi(x,\xi).
\]
Let $H_0=-\Delta$ and
$R_0^+(k^2)=(H_0-k^2-i0)^{-1}$, where $i0$ denotes the limit
as $\varepsilon\downarrow0$ of the resolvent at $k^2+i\varepsilon$.
At zero we write $R_0^+(0)=G_0=(-\Delta)^{-1}$. The free kernel is
\begin{equation}\label{eq:free-kernel}
 R_0^+(k^2)(x,y)=\frac{e^{ik|x-y|}}{4\pi|x-y|},\qquad k\ge0.
\end{equation}
Using this kernel and the limiting absorption principle
\cite{Agmon,Ikebe}, we obtain the Lippmann--Schwinger equation
\begin{equation}\label{eq:LS}
 \varphi(x,\xi)=e^{ix\cdot\xi}
 -\frac1{4\pi}\int_{\R^3}
       \frac{e^{i|\xi||x-y|}}{|x-y|}V(y)\varphi(y,\xi)\,dy.
\end{equation}
The outgoing construction goes back to Ikebe \cite{Ikebe}.
For the approximation argument in Section~\ref{sec:cancellation}
we shall need a bound uniform in $x$ and in $\xi$ on compact
frequency annuli. We prove the following result in
Section~\ref{subsec:inverse}, immediately after
Lemma~\ref{lem:positive}.

\begin{theorem}\label{thm:generalized}
Under Assumption A, for every $\xi\ne0$ there is a unique
outgoing scattered part $v(\cdot,\xi)\in C_0$ such that
$\varphi(x,\xi)=e^{ix\cdot\xi}+v(x,\xi)$ satisfies
\eqref{eq:LS}. The function $\varphi$ also satisfies
\eqref{eq:eigenfunction-equation}.
If $D\subset\R^3\setminus\{0\}$ is compact, then
$\varphi$ and $v$ are bounded and continuous on $\R^3\times D$.
\end{theorem}

\subsection{Distorted Fourier transform}
\label{sec:distorted}

We recall the spectral representation for Schr\"odinger operators
with short-range (SR) potentials. Let
$V:\mathbb R^n\to\mathbb R$ be a measurable potential satisfying
Agmon's short-range condition
\cite[condition (5.15)]{Agmon}
\[
\sup_{x\in\mathbb R^n}
\bigg(\langle x\rangle^{2+2\varepsilon}
\int_{|y-x|\le1}|V(y)|^2|x-y|^{-n+\nu}\,dy\bigg)<\infty
\]
for some $\varepsilon>0$ and $0<\nu<4$.
The potential in Assumption A falls within this short-range class.

Let $H=-\Delta+V$.
By Agmon's spectral theorem in
\cite[Theorem 6.1]{Agmon},
\[
L^2(\mathbb R^n)
=L^2_{\mathrm{ac}}(\mathbb R^n)\oplus L^2_b(\mathbb R^n),
\]
where $L^2_b$ is the closed span of the eigenfunctions and
$L^2_{\mathrm{ac}}$ is the absolutely continuous subspace.

Of the two families $\varphi_\pm$ in
\cite[Theorem 5.1]{Agmon}, we use $\varphi_-$ and write
$\FV$ for the associated transform $\mathcal F_-$.

\begin{theorem}[{\cite[Theorem 6.2]{Agmon}}]
\label{thm:dft}
Let $V$ satisfy the short-range condition above, and let
$\varphi=\varphi_-$ in Agmon's notation.
Then the distorted Fourier transform
$\mathcal F_V$ is unitary from $L^2_{\mathrm{ac}}(\mathbb R^n)$ onto
$L^2(\mathbb R^n)$, with
\[
\mathcal F_Vf(\xi)
=(2\pi)^{-n/2}\int_{\mathbb R^n}
\overline{\varphi(x,\xi)}f(x)\,dx
\]
in the spectral sense, and
\[
\mathcal F_V Hf
=|\xi|^2\mathcal F_Vf,\quad f\in D(H).
\]
With the extension by zero on $L^2_b$ specified above,
we also have
\[
 \mathcal F_V^*\mathcal F_V=\Pac(H),\qquad
 \mathcal F_V\mathcal F_V^*=I.
\]
In particular,
\[
e^{-itH}\Pac(H)
=\mathcal F_V^*e^{-it|\xi|^2}\mathcal F_V.
\]
\end{theorem}

We now return to dimension three under Assumption A and
verify that the functions in Theorem~\ref{thm:generalized}
give the family $\varphi_-$ in Agmon's representation.
Since $H$ has no positive eigenvalues \cite{IonescuJerison},
the boundary value $R_H^+(k^2)=(H-k^2-i0)^{-1}$ exists for
every $k>0$ by \cite[Theorem 4.2]{Agmon}.
For $h\in L^2(\Sph)$, write
\[
 E_kh(x)=\int_{\Sph}e^{ikx\cdot\omega}h(\omega)\,d\omega.
\]
Integrating \eqref{eq:LS} against $h$ and recalling the
definition of $T_k$, we obtain
\[
 T_kh=-R_0^+(k^2)\bigl(V(E_kh+T_kh)\bigr).
\]
Indeed, $h\in L^1(\Sph)$ and Theorem~\ref{thm:generalized}
bounds $\varphi(x,k\omega)$ uniformly in $x$ and $\omega$
for fixed $k$. Since $V\in L^1\cap L^\infty$, Fubini's
theorem applies.

Both $VE_kh$ and $VT_kh$ belong to $L^2_1$.
We may therefore apply $I-R_H^+(k^2)V$ to both sides and
use the resolvent identity
\[
 (I-R_H^+(k^2)V)R_0^+(k^2)=R_H^+(k^2)
 \quad\text{from }L^2_1\text{ to }L^2_{-1}.
\]
The terms involving $R_H^+(k^2)(VT_kh)$ cancel, leaving
\[
 \int_{\Sph}\varphi(\cdot,k\omega)h(\omega)\,d\omega
 =E_kh+T_kh
 =E_kh-R_H^+(k^2)(VE_kh).
\]
By \cite[Theorem~5.1(iv), (5.18)]{Agmon}, the right-hand side
is the angular integral of $\varphi_-$ against $h$.
Both angular integrals are continuous in $x$, by
Theorem~\ref{thm:generalized} and part~(iii) of Agmon's theorem,
respectively. Hence they agree for every $x$.
As $h$ is arbitrary, $\varphi(x,k\,\cdot)=\varphi_-(x,k\,\cdot)$
in $L^2(\Sph)$ for every $x$ and $k>0$.
We use the jointly continuous representative $\varphi$ below.

Since $V_-=\max\{-V,0\}\in L^{3/2}$, the
Cwikel--Lieb--Rozenblum bound \cite{FrankCLR} gives finitely
many negative eigenvalues, counting multiplicities.
Let $e_1,\ldots,e_m$ be an orthonormal basis of $L^2_b$,
with $He_j=E_je_j$ and $E_j<0$.
By Theorem \ref{thm:dft}, for $f\in L^2(\mathbb R^3)$,
\begin{align}
e^{-itH}f(x)
&=e^{-itH}P_b(H)f(x)
 +e^{-itH}\Pac(H)f(x)\notag\\
\label{eq:dft}
&=\sum_{j=1}^m
e^{-itE_j}\langle f,e_j\rangle e_j(x)
+(2\pi)^{-3/2}\int_{\mathbb R^3}
\varphi(x,\xi)e^{-it|\xi|^2}
\mathcal{F}_Vf(\xi)\mathrm{d}\xi,
\end{align}
where $\Pac$ and $P_b$ denote the orthogonal projections of
$L^2(\mathbb R^3)$ onto $L^2_{\mathrm{ac}}(\mathbb R^3)$ and
$L^2_b(\mathbb R^3)$, respectively.
The spectral integral is understood as an $L^2$ limit of
annular spectral truncations.
\subsection{Sobolev spaces associated with Schr\"odinger operators}

We define the inhomogeneous Sobolev spaces associated with $H$
on $L^2_{\mathrm{ac}}$ and compare them with the ordinary
Sobolev spaces. The spectral multipliers in the definition below
act on this subspace, where $H$ has spectrum $[0,\infty)$.

Choose a nonnegative $\rho\in C_c^\infty((1/2,2))$ such that
\[
 \sum_{j\in\mathbb Z}\rho_j(k)=1\quad(k>0),
 \qquad \rho_j(k)=\rho(2^{-j}k).
\]
Let $\Phi(k)=1-\sum_{j=1}^\infty\rho_j(k)$
for $k\ge0$. This function is equal to one near zero and is
supported in $[0,2]$.

\begin{definition}
For $s\ge0$, the space $H_V^s$ consists of the functions
$u\in L^2_{\mathrm{ac}}$ for which
\begin{equation}\label{eq:perturbed-Sobolev}
 \|u\|_{H_V^s}
 :=\|\Phi(\sqrt H)u\|_{L^2}
 +\left\|\left(\sum_{j=1}^\infty
        2^{2js}|\rho_j(\sqrt H)u|^2\right)^{1/2}\right\|_{L^2}
 <\infty.
\end{equation}
\end{definition}

For $V=0$, this norm is equivalent to the ordinary $H^s$ norm.
The same comparison holds under Assumption A in the following range.

\begin{proposition}\label{prop:Sobolev}
Let $0\le s\le2$. Then
$H_V^s=H^s\cap L^2_{\mathrm{ac}}$, with
equivalent norms. Moreover,
\begin{equation}\label{eq:norm-compare}
 \|\br{\xi}^{s}\FV f\|_{L^2}
 \sim\|\Pac(H)f\|_{H_V^s}
 \sim\|\Pac(H)f\|_{H^s}
 \lesssim\|f\|_{H^s}.
\end{equation}
\end{proposition}

\begin{proof}
The dyadic partition of unity and finite overlap give
\[
 |\Phi(k)|^2+
 \sum_{j=1}^\infty2^{2js}|\rho_j(k)|^2\sim\br{k}^{2s}.
\]
Thus the spectral theorem, Tonelli's theorem, and Theorem
\ref{thm:dft} yield
\begin{equation}\label{eq:LP-spectral-norm}
 \|u\|_{H_V^s}^2\sim
 \int_{\R^3}\br{\xi}^{2s}|\FV u(\xi)|^2\,d\xi,
 \qquad u\in L^2_{\mathrm{ac}}.
\end{equation}
To compare with the ordinary Sobolev norm, take
$c_V=1+\|V\|_{L^\infty}$. Since $c_V+H\ge I$ and $V$ is bounded,
for $u\in H^2$ we have
\[
 \|(c_V+H)u\|_{L^2}\lesssim_V\|u\|_{H^2},\qquad
 \|u\|_{H^2}\lesssim\|u\|_{L^2}+\|\Delta u\|_{L^2}
 \lesssim_V\|(c_V+H)u\|_{L^2}.
\]
Interpolation with $L^2$ gives
$\|(c_V+H)^{s/2}u\|_{L^2}\sim_V\|u\|_{H^s}$ for $0\le s\le2$.
For $u\in L^2_{\mathrm{ac}}$, the distorted Fourier representation gives
\[
 \|(c_V+H)^{s/2}u\|_{L^2}^2
 =\int(c_V+|\xi|^2)^s|\FV u(\xi)|^2\,d\xi
 \sim\|u\|_{H_V^s}^2.
\]
This proves the equivalence of spaces and norms. Since
$\Pac(H)$ commutes with $H$ and is an $L^2$ contraction,
\[
 \|(c_V+H)^{s/2}\Pac(H)f\|_{L^2}
 \le\|(c_V+H)^{s/2}f\|_{L^2}.
\]
Together with \eqref{eq:LP-spectral-norm}, this proves
\eqref{eq:norm-compare}.
\end{proof}

\subsection{Free evolution and time Sobolev embedding}\label{subsec:free}

We recall the free reverse mixed-norm estimate
$(S_{q,r})$ in \cite[Section~1]{LeeRogersVargas}, writing
$p,q$ for the spatial and temporal exponents denoted there by
$q,r$, respectively.
For $4/p+1/q<3/2$, see the discussion following Conjecture~1
in that paper. On the line $4/p+1/q=3/2$,
\cite[Theorem~2(ii)]{LeeRogersVargas} applies throughout
our range, since the spatial threshold $2(n+3)/(n+1)$ equals
$3$ in dimension three.

\begin{theorem}[Free mixed-norm estimate]\label{thm:free}
Let $3<p<\infty$, $2\le q<\infty$, and
$4/p+1/q\le3/2$. Then
\begin{equation}\label{eq:free-reverse}
 \|e^{it\Delta}g\|_{L_x^pL_t^q}
 \lesssim_{p,q}\|g\|_{\dot H^{s_{p,q}}},
 \qquad s_{p,q}=\frac32-\frac3p-\frac2q.
\end{equation}
\end{theorem}

The free estimate controls the plane-wave contribution. For the
scattered contribution, we use the one-dimensional homogeneous
Sobolev embedding 
\begin{equation}\label{eq:time-Sobolev-2}
 \|u\|_{L_t^q}\lesssim_q\||D_t|^\alpha u\|_{L_t^2},
 \qquad \alpha=\frac12-\frac1q,\quad 2<q<\infty.
\end{equation}
Here $\mathcal F_tu(\tau)=(2\pi)^{-1/2}\int e^{-it\tau}u(t)\,dt$
and
$\mathcal F_t(|D_t|^\alpha u)(\tau)=|\tau|^\alpha\mathcal F_tu(\tau)$.
We apply this inequality to the scattered term in
Section \ref{subsec:upper}.

\section{Proof of Theorem \ref{thm:main}}

We first study the inverse in the Lippmann--Schwinger equation
and derive the angular estimates for the scattered part.
These give sufficiency in Section~\ref{subsec:upper}.
For necessity, we concentrate the spectral data near zero in
Section~\ref{subsec:time-necessity} to obtain $q\ge4$ and
translate the initial data to spatial infinity in
Section~\ref{subsec:translation} to recover the free restrictions.

\subsection{The inverse in the Lippmann--Schwinger equation}
\label{subsec:inverse}

To estimate $v(x,k\omega)$ through the Lippmann--Schwinger
equation \eqref{eq:LS}, we factor $V=bJb$, where
$b(x)=|V(x)|^{1/2}$ and $J$ is multiplication by $-1$ on
$\{V<0\}$ and by $1$ on its complement. Thus $J^*=J$ and
$J^2=I$. Define the operators on $L^2$ by
\begin{equation}\label{eq:A}
 A(k)=J+K(k),\qquad K(k)=bR_0^+(k^2)b,\qquad k\ge0.
\end{equation}
The representation \eqref{eq:v-rep} below reduces estimates for
$v$ to bounds for $R_0^+(k^2)b$ and $A(k)^{-1}$. We first
control the inverse away from zero, then analyze its
zero-energy singularity.

\begin{lemma}\label{lem:positive}
Under Assumption A, $K(k)$ is compact for every $k\ge0$, and
$A(k)$ is continuous on $[0,\infty)$ in $\mathcal B(L^2)$.
For each $k>0$, $A(k)$ is invertible on $L^2$. Moreover, for
every $k_0>0$,
\begin{equation}\label{eq:A-away}
 \sup_{k\ge k_0}\|A(k)^{-1}\|_{\mathcal B(L^2)}<\infty.
\end{equation}
\end{lemma}

\begin{proof}
We divide the proof into several steps.

\subparagraph{Step 1. Compactness of $K(k)$ and norm continuity of $A(k)$.}
We first establish the following estimate, which will be used repeatedly below. For $0<\alpha<3$ and $\rho>3$,
\begin{equation}\label{eq:spatial}
 \int_{\R^3}|x-y|^{-\alpha}\br{y}^{-\rho}\,dy
 \lesssim\br{x}^{-\alpha}.
\end{equation}
We briefly verify this estimate.
For $|x|\le2$, we split the integral into $|x-y|<1$ and $|x-y|\ge 1$, then we obtain
$$\int_{\mathbb R^3}|x-y|^{-\alpha}\langle y\rangle^{-\rho}\,dy\leq \int_{|z|<1}|z|^{-\alpha}\,dz+\int_{\mathbb R^3}\langle y\rangle^{-\rho}\,dy\lesssim 1.$$
Now let $|x|>2$.
On the region  $|x-y|\le |x|/2$, the triangle inequality gives $|y|\ge |x|-|x-y|\ge |x|/2.$ Consequently,
$$\int_{|x-y|\le |x|/2}|x-y|^{-\alpha}\langle y\rangle^{-\rho}\,dy\lesssim |x|^{-\rho}\int_{|z|\le |x|/2}|z|^{-\alpha}\,dz\lesssim |x|^{-\alpha}.$$
On the complementary region
$$\int_{|x-y|>|x|/2}|x-y|^{-\alpha}\langle y\rangle^{-\rho}\,dy\le 2^\alpha|x|^{-\alpha}\int_{\mathbb R^3}\langle y\rangle^{-\rho}\,dy\lesssim |x|^{-\alpha}.$$
This proves \eqref{eq:spatial}.

Cauchy--Schwarz and \eqref{eq:spatial}, with $\alpha=2$ and
$\rho=\delta$, give, uniformly for $k\ge0$,
\begin{equation}\label{eq:Rb-pointwise}
 \begin{aligned}
 |R_0^+(k^2)bh(x)|
 &\le\frac1{4\pi}
 \left(\int_{\R^3}\frac{|V(y)|}{|x-y|^2}\,dy\right)^{1/2}\|h\|_{L^2}\\
 &\lesssim\br{x}^{-1}\|h\|_{L^2}.
 \end{aligned}
\end{equation}
Consequently, $R_0^+(k^2)b$ maps $L^2$ to $L^\infty$ and to
$L^2_{-1}$, since $\int\br{x}^{-4}\,dx<\infty$.
Moreover,
\[
 \|K(k)\|_{\mathrm{HS}}^2
 =\frac1{16\pi^2}\iint
 \frac{|V(x)||V(y)|}{|x-y|^2}\,dx\,dy
 \lesssim\int |V(x)|\br{x}^{-2}\,dx<\infty.
\]
Here $\|\cdot\|_{\mathrm{HS}}$ denotes the Hilbert--Schmidt norm,
the $L^2$ norm of the integral kernel. Thus $K(k)$ is compact.
Since $A(k)=J(I+JK(k))$, $A(k)$ is Fredholm of index zero.

The elementary inequality $|e^{ikr}-e^{i\ell r}|\le|k-\ell|r$
also yields
\begin{equation}\label{eq:A-lipschitz}
 \|A(k)-A(\ell)\|_{\mathcal B(L^2)}
 \le\|K(k)-K(\ell)\|_{\mathrm{HS}}
 \le\frac{|k-\ell|}{4\pi}\|b\|_{L^2}^2.
\end{equation}
In particular, $A(k)$ is continuous in operator norm, including at zero.

\subparagraph{Step 2. Invertibility for $k>0$.}
By Step 1, $A(k)$ is Fredholm of index zero, so it suffices
to prove injectivity.

Assumption A implies $V\in L^{3/2,1}$. Indeed, its decreasing
rearrangement satisfies
\[
 V^*(t):=\inf\{a\ge0:\ |\{x:|V(x)|>a\}|\le t\}
 \lesssim\min(1,t^{-\delta/3}).
\]
Since $\delta>3$, the defining Lorentz norm is finite,
\[
 \|V\|_{L^{3/2,1}}
 =\int_0^\infty t^{2/3}V^*(t)\,\frac{dt}{t}<\infty.
\]
By \cite[Lemma 3.2]{BeceanuSchlag},
$I+R_0^+(k^2)V$ is therefore invertible on $L^\infty$ for each
$k>0$. Suppose that $A(k)h=0$, and set
$w=-R_0^+(k^2)bh$. By
\eqref{eq:Rb-pointwise} $w\in L^\infty$; from $A(k)h=0$, we have
\[
 bw=-bR_0^+(k^2)bh=Jh,\qquad
 Vw=bJbw=bh,
\]
which give $(I+R_0^+(k^2)V)w=0$, so $w=0$ and $h=Jbw=0$.
Thus $A(k)$ is injective and hence invertible.

\subparagraph{Step 3. Uniform bounds for $k\ge k_0$.}
By \eqref{eq:A-lipschitz} and Step~2, $A(k)$ is norm continuous
and invertible for $k>0$. Since inversion is continuous on the
group of invertible operators, $A(k)^{-1}$ is uniformly bounded
on each compact interval $[k_0,K]\subset(0,\infty)$.

To control large $k$, we use the weighted limiting absorption
estimate for the free resolvent
\cite{Agmon,GoldbergSchlagLAP,ErdoganSchlagII},
\begin{equation}\label{eq:free-lap}
 \|R_0^+(k^2)F\|_{L^2_{-1}}
 \lesssim k^{-1}\|F\|_{L^2_1},\qquad k\ge1.
\end{equation}
Put
$M_b=\|\br{\cdot}b\|_{L^\infty}<\infty$. Multiplication by $b$ maps
$L^2$ to $L^2_1$ and $L^2_{-1}$ to $L^2$, both with norm
at most $M_b$. It follows from \eqref{eq:free-lap} that
\[
 \|K(k)\|_{\mathcal B(L^2)}\le C M_b^2 k^{-1},\qquad k\ge1.
\]
Choose $K>\max\{k_0,1\}$ sufficiently large that $CM_b^2/K\le1/2$,
where $C$ is the constant in the preceding estimate.
Then, for every $k\ge K$, we have
\[
 \|JK(k)\|_{\mathcal B(L^2)}
 \le \|K(k)\|_{\mathcal B(L^2)}
 \le \frac{CM_b^2}{k}
 \le \frac12.
\]
Using $J^2=I$, we factor $A(k)$ as
\[
 A(k)=J+K(k)=J\bigl(I+JK(k)\bigr).
\]
The Neumann series for $I+JK(k)$ converges in operator norm.
Consequently,
\[
 A(k)^{-1}=\bigl(I+JK(k)\bigr)^{-1}J
 =\sum_{n=0}^{\infty}(-JK(k))^nJ,
\]
and therefore
\[
 \|A(k)^{-1}\|_{\mathcal B(L^2)}
 \le \sum_{n=0}^{\infty}\|JK(k)\|_{\mathcal B(L^2)}^n
 \le \sum_{n=0}^{\infty}2^{-n}=2,
 \qquad k\ge K.
\]
Combining this estimate with the bound on the compact interval
$[k_0,K]$, we obtain
\[
 \sup_{k\ge k_0}\|A(k)^{-1}\|_{\mathcal B(L^2)}
 \le \max\left\{
 \sup_{k_0\le k\le K}\|A(k)^{-1}\|_{\mathcal B(L^2)},\,2
 \right\}<\infty.
\]
This proves \eqref{eq:A-away}.
\end{proof}

\begin{proof}[Proof of Theorem~\ref{thm:generalized}]
Write $\xi=k\omega$ with $k>0$ and put $e_\xi(x)=e^{ix\cdot\xi}$.
Since $b\in L^2$, Lemma~\ref{lem:positive} allows us to set
$u=A(k)^{-1}(be_\xi)$. Define
\begin{equation}\label{eq:v-rep}
 v(\cdot,k\omega)
 =-R_0^+(k^2)bu
 =-R_0^+(k^2)bA(k)^{-1}(be_\xi).
\end{equation}
For $\varphi=e_\xi+v$, the identity $A(k)u=be_\xi$ gives
$b\varphi=Ju$ and hence $V\varphi=bu$.
This proves \eqref{eq:LS}, from which
\eqref{eq:eigenfunction-equation} follows in distributions.
Conversely, any bounded solution of \eqref{eq:LS} satisfies
$Jb\varphi\in L^2$ and
$A(k)(Jb\varphi)=be_\xi$.
Thus $Jb\varphi=u$, proving uniqueness.

Let $D\subset\R^3\setminus\{0\}$ be compact.
By dominated convergence, $be_\xi$ depends
continuously on $\xi$ in $L^2$, and so does $u$ by
Lemma~\ref{lem:positive}. In particular, \eqref{eq:Rb-pointwise}
gives
\[
 \sup_{\xi\in D}|v(x,\xi)|\lesssim_{D,V}\br{x}^{-1}.
\]
To see the joint continuity, it suffices to check that
$e^{ik|x-y|}b(y)/|x-y|$ depends continuously on $(x,k)$ in
$L_y^2$. For $|x-x_0|<r$, its squared $L^2$ norm on
$B(x_0,2r)$ is at most
$\|V\|_{L^\infty}\int_{|z|<3r}|z|^{-2}\,dz=O(r)$.
On the complement we apply dominated convergence and then
let $r\downarrow0$. This also gives $v(\cdot,\xi)\in C_0$.

It remains to verify the radiation condition.
Write $R=|x|$ and choose $0<\theta<\min\{1,\delta-3\}$.
Since
\[
 \left|1-\frac{x}{R}\cdot\frac{x-y}{|x-y|}\right|
 \le \left|\frac{x}{R}-\frac{x-y}{|x-y|}\right|
 \le 2\min\{1,|y|/R\}\le 2(|y|/R)^\theta,
\]
differentiating the kernel in \eqref{eq:LS} gives
\[
 \begin{aligned}
 R|(\partial_R-ik)v(x,\xi)|
 &\lesssim_\xi
 R\int_{\R^3}\frac{\br{y}^{-\delta}}{|x-y|^2}\,dy
 +R^{1-\theta}\int_{\R^3}
       \frac{\br{y}^{-\delta+\theta}}{|x-y|}\,dy\\
 &\lesssim_\xi R^{-1}+R^{-\theta},\qquad R\ge1.
 \end{aligned}
\]
Here we used $|V(y)\varphi(y,\xi)|\lesssim_\xi\br{y}^{-\delta}$
and applied \eqref{eq:spatial} with $\delta-\theta>3$.
\end{proof}

We next determine the leading term of $A(k)^{-1}$ as $k\downarrow0$.

\Needspace{15\baselineskip}
\begin{lemma}\label{lem:zero}
There exists a real unit vector $\phi\in L^2$ such that
$\ker A(0)=\operatorname{span}\{\phi\}$. Define
\[
 \psi=-G_0b\phi,\qquad
 \mu=\int_{\R^3}b(x)\phi(x)\,dx,\qquad
 \gamma=\frac{|\mu|^2}{4\pi}.
\]
Then $\psi$ is a resonance function and $\mu\ne0$. If $P$ is
the orthogonal projection onto $\operatorname{span}\{\phi\}$,
then
\begin{equation}\label{eq:A-pole}
 A(k)^{-1}=\frac{1}{i\gamma k}P+O_{\mathcal B(L^2)}(1),
 \qquad k\downarrow0.
\end{equation}
Here $O_{\mathcal B(L^2)}(1)$ denotes a remainder whose operator
norm on $L^2$ is uniformly bounded for sufficiently small $k>0$.
\end{lemma}

\begin{proof}
We divide the proof into several steps.

\subparagraph{Step 1. Identification and dimension of $\ker A(0)$.}
Recall that $G_0$ is the Newton potential with kernel
$(4\pi|x-y|)^{-1}$. Let $h\in\ker A(0)$ and set $\psi=-G_0bh$.
Since $A(0)=J+bG_0b$, the equation $A(0)h=0$ gives $b\psi=Jh$.
It follows from $V=bJb$ and $J^2=I$ that $V\psi=bh$. Hence
\[
 -\Delta\psi=-bh=-V\psi
\]
in distributions. Thus $H\psi=0$. The estimate
\eqref{eq:Rb-pointwise} at $k=0$ gives
\[
 |\psi(x)|\lesssim\br{x}^{-1}\|h\|_{L^2}.
\]
Then for every $\sigma>1/2$, we have
$$\|\psi\|_{L_{-\sigma}^2}^2=\int_{\mathbb R^3}\langle x\rangle^{-2\sigma}|\psi(x)|^2\,dx\lesssim\|h\|_{L^2}^2\int_{\mathbb R^3}\langle x\rangle^{-2-2\sigma}\,dx<\infty,$$
thus $\psi\in L^2_{-\sigma}$. The identity $h=Jb\psi$ recovers $h$
from $\psi$.

Conversely, take a resonance function $\psi$ supplied by
Assumption A and set $h=Jb\psi$. Since $\br{x}b\in L^\infty$
and $\psi\in L^2_{-1}$, we have
\[
 \|h\|_{L^2}
 \le \|\br{x}b\|_{L^\infty}\|\psi\|_{L^2_{-1}}<\infty.
\]
By construction, $bh=V\psi$. The equation $H\psi=0$ therefore gives
\[
 -\Delta(\psi+G_0bh)=-V\psi+bh=0
\]
in distributions. By \eqref{eq:Rb-pointwise},
$G_0bh\in L^2_{-1}$, so $\psi+G_0bh\in L^2_{-1}$.
Weyl's lemma gives a smooth harmonic representative of this
function.

For fixed $x_0\in\R^3$ and $R\ge 2(1+|x_0|)$, the mean-value
formula and Cauchy--Schwarz give
\[
 \begin{aligned}
 |(\psi+G_0bh)(x_0)|^2
 &\lesssim R^{-3}
 \int_{B(x_0,R)}|(\psi+G_0bh)(x)|^2\,dx\\
 &\lesssim R^{-1}\|\psi+G_0bh\|_{L^2_{-1}}^2.
 \end{aligned}
\]
The last bound uses $\br{x}\lesssim R$ on $B(x_0,R)$.
Letting $R\to\infty$ gives $\psi=-G_0bh$. Consequently,
\[
 A(0)h=Jh+bG_0bh=b(\psi+G_0bh)=0.
\]
Since $\psi\ne0$, the identity $\psi=-G_0bh$ implies $h\ne0$.
Thus $\ker A(0)\ne\{0\}$.

Let $h\in\ker A(0)$ and set $\psi=-G_0bh$. By the preceding
argument, $H\psi=0$, $h=Jb\psi$, and
\[
 |\psi(y)|\lesssim \br{y}^{-1}\|h\|_{L^2}.
\]
Combining this bound with the decay of $V$, we find that
$F_h=bh=V\psi$ satisfies
\begin{equation}\label{eq:source-decay}
 |F_h(y)|\lesssim \br{y}^{-\delta-1}\|h\|_{L^2},
\end{equation}
Consequently,
\begin{equation}
\label{eq:source-moment}
    \int_{\R^3}(1+|y|)|F_h(y)|\,dy\lesssim \|h\|_{L^2}.
\end{equation}

Set $m_h=\int_{\R^3}F_h(y)\,dy$ and $R=|x|\ge2$. Since $\psi=-G_0F_h$, replacing the kernel $|x-y|^{-1}$ by $|x|^{-1}$
yields the term $-m_h/(4\pi |x|)$. The difference is therefore
\[
 \psi(x)+\frac{m_h}{4\pi |x|}
 =-\frac{1}{4\pi}\int_{\R^3}
 \left(\frac{1}{|x-y|}-\frac{1}{|x|}\right)F_h(y)\,dy.
\]
For $|y|\le |x|/2$, the triangle inequality gives $|x-y|\ge |x|/2$ and
$\bigl||x|-|x-y|\bigr|\le |y|$, then we have
\[
 \left|\frac{1}{|x-y|}-\frac{1}{|x|}\right|
 =\frac{\bigl||x|-|x-y|\bigr|}{|x||x-y|}
 \le \frac{2|y|}{|x|^2}.
\]
The estimate \eqref{eq:source-moment} therefore yields
\[
 \int_{|y|\le |x|/2}
 \left|\frac{1}{|x-y|}-\frac{1}{|x|}\right||F_h(y)|\,dy
 \lesssim |x|^{-2}\|h\|_{L^2}.
\]

For $|y|>|x|/2$, we have $1\le 2|y|/|x|$, thus
\[
 \frac{1}{|x|}\int_{|y|>|x|/2}|F_h(y)|\,dy
 \le \frac{2}{|x|^2}\int_{\R^3}|y|\,|F_h(y)|\,dy
 \lesssim |x|^{-2}\|h\|_{L^2}.
\]
On the same region, $\br{y}^{-1}\le 2/|x|$, so
\[
 |F_h(y)|\lesssim R^{-1}\br{y}^{-\delta}\|h\|_{L^2}.
\]
Applying \eqref{eq:spatial} with $\alpha=1$ and $\rho=\delta$
gives
\[
 \begin{aligned}
 \int_{|y|>R/2}\frac{|F_h(y)|}{|x-y|}\,dy
 \lesssim \frac{\|h\|_{L^2}}{R}
   \int_{\R^3}\frac{\br{y}^{-\delta}}{|x-y|}\,dy
 \lesssim \frac{\|h\|_{L^2}}{R\br{x}}
 \lesssim R^{-2}\|h\|_{L^2}.
 \end{aligned}
\]
Combining these bounds gives
\begin{equation}\label{eq:resonance-asymptotic}
 \psi(x)=-\frac{m_h}{4\pi|x|}+O(|x|^{-2})\|h\|_{L^2},
 \qquad |x|\ge2.
\end{equation}

If $m_h=0$, then \eqref{eq:resonance-asymptotic} gives
$|\psi(x)|\lesssim |x|^{-2}\|h\|_{L^2}$ for $|x|\ge2$,  so $\psi\in L^2$.
As $V$ is bounded, the equation $-\Delta\psi=-V\psi$ gives
$-\Delta\psi\in L^2$. By Plancherel, both $\widehat\psi$
and $|\xi|^2\widehat\psi$ are in $L^2$, hence
$\psi\in H^2=D(H)$. Since zero is not an eigenvalue and
$H\psi=0$, we obtain $\psi=0$ and therefore $h=Jb\psi=0$.

Now suppose that $h_1,h_2\in\ker A(0)$ are linearly independent.
Since $h_1\ne0$, the preceding implication gives $m_{h_1}\ne0$.
The vector
\[
 h=h_2-\frac{m_{h_2}}{m_{h_1}}h_1
\]
is a nonzero element of $\ker A(0)$ by linear independence.
But $m_h=m_{h_2}-(m_{h_2}/m_{h_1})m_{h_1}=0$, which forces
$h=0$. Thus the kernel has dimension at most one. The
existence of a nonzero kernel vector then gives
$\dim\ker A(0)=1$.

Since $A(0)$ commutes with complex conjugation, its one-dimensional
kernel admits a real unit generator $\phi$. Applying the preceding
construction to $\phi$, we obtain
\[
 \psi=-G_0b\phi,\qquad
 \mu=m_\phi=\int_{\R^3}b(y)\phi(y)\,dy.
\]
Since $m_h=0$ implies $h=0$ and $\phi\ne0$, we have $\mu\ne0$.
The expansion \eqref{eq:resonance-asymptotic} with $h=\phi$ gives
\[
 \psi(x)=-\frac{\mu}{4\pi|x|}+O(|x|^{-2}).
\]
For sufficiently large $|x|$, the remainder is bounded by
$|\mu|/(8\pi|x|)$, so $|\psi(x)|\ge|\mu|/(8\pi|x|)$.
This lower bound gives $\psi\notin L^2$. The construction also
gives $H\psi=0$ and $\psi\in L^2_{-\sigma}$ for every
$\sigma>1/2$. Thus $\psi$ is a zero-energy resonance function.
\subparagraph{Step 2. Block decomposition and invertibility of $D(k)$.}
Let $Ph=\ip{h}{\phi}\phi$ be the orthogonal projection onto
$\ker A(0)=\mathbb C\phi$, and set $Q=I-P$. Relative to
$L^2=\mathbb C\phi\oplus QL^2$, write
$$h=\alpha\phi +z,\qquad \alpha\in\mathbb C, \quad z\in QL^2,$$
With respect to this decomposition, we have
\[
 A(k)=
 \begin{pmatrix}
 a(k)&\ell(k)\\
 c(k)&D(k)
 \end{pmatrix},
\]
where
\[
 \begin{aligned}
 a(k)&=\ip{A(k)\phi}{\phi},
 & c(k)&=QA(k)\phi,\\
 \ell(k)v&=\ip{A(k)z}{\phi},
 & D(k)&=\left.QA(k)Q\right|_{QL^2}.
 \end{aligned}
\]

Since $A(0)\phi=0$, we have $a(0)=0$ and $c(0)=0$.
By self-adjointness, for $z\in QL^2$,
\[
 \ell(0)z=\ip{A(0)z}{\phi}=\ip{z}{A(0)\phi}=0.
\]
Thus $A(0)$ maps $QL^2$ into itself, and $D(0)z=A(0)z$
for $z\in QL^2$.

If $D(0)z=0$ for $z\in QL^2$, then
$z\in\ker A(0)\cap QL^2=\{0\}$. Hence $D(0)$ is injective.
Since $A(0)$ is Fredholm, its range is closed.
Self-adjointness therefore gives
\[
 \operatorname{Ran}A(0)=(\ker A(0))^\perp=QL^2.
\]
Given $g\in QL^2$, choose $u\in L^2$ with $A(0)u=g$. Since
$Pu\in\ker A(0)$, we have $D(0)Qu=A(0)Qu=g$. Thus $D(0)$
is surjective, and the bounded inverse theorem gives
$D(0)^{-1}\in\mathcal B(QL^2)$.

Using $c(0)=\ell(0)=0$, we obtain
\[
 \begin{aligned}
 c(k)&=Q\bigl(A(k)-A(0)\bigr)\phi,\\
 \ell(k)z&=\ip{\bigl(A(k)-A(0)\bigr)z}{\phi},
 \qquad z\in QL^2,\\
 D(k)-D(0)&=\left.Q\bigl(A(k)-A(0)\bigr)Q\right|_{QL^2}.
 \end{aligned}
\]
Since $\|Q\|_{\mathcal B(L^2)}\le1$ and $\|\phi\|_{L^2}=1$,
\eqref{eq:A-lipschitz} gives
\begin{equation}\label{eq:offdiagonal}
 \begin{aligned}
 \|c(k)\|_{L^2}+\|\ell(k)\|_{\mathcal B(QL^2,\mathbb C)}
 &\lesssim k,\\
 \|D(k)-D(0)\|_{\mathcal B(QL^2)}
 &\lesssim k.
 \end{aligned}
\end{equation}
In particular, for sufficiently small $k>0$,
\[
 \|D(0)^{-1}(D(k)-D(0))\|_{\mathcal B(QL^2)}
 \le \tfrac12.
\]
The second factor in
\[
 D(k)=D(0)\bigl[I+D(0)^{-1}(D(k)-D(0))\bigr]
\]
is therefore invertible by a Neumann series, and its inverse
has norm at most $2$. Consequently,
\[
 \|D(k)^{-1}\|_{\mathcal B(QL^2)}
 \le 2\|D(0)^{-1}\|_{\mathcal B(QL^2)}.
\]
\subparagraph{Step 3. Expansion of $a(k)$.}
Set $F=b\phi=V\psi$. Applying \eqref{eq:source-moment} with
$h=\phi$ gives
\[
 \int_{\R^3}(1+|x|)|F(x)|\,dx<\infty.
\]
Since $A(0)\phi=0$ and $F$ is real-valued, we obtain
\begin{align*}
 a(k)&=\ip{(A(k)-A(0))\phi}{\phi}
 =\frac1{4\pi}\iint
 \frac{e^{ik|x-y|}-1}{|x-y|}F(y)F(x)\,dy\,dx.
\end{align*}
For $r\ge0$, $|e^{ikr}-1-ikr|\le k^2r^2/2$. Therefore
\[
 \left|a(k)-\frac{ik}{4\pi}\left(\int F\right)^2\right|
 \le\frac{k^2}{8\pi}\iint|x-y||F(y)F(x)|\,dy\,dx.
\]
The double integral is at most
$2\|F\|_{L^1}\||\cdot|F\|_{L^1}$, since $|x-y|\le|x|+|y|$.
Since $\int F=\mu$ and $F$ is real, we obtain
\begin{equation}\label{eq:a-expansion}
 a(k)=i\gamma k+O(k^2),\qquad
 \gamma=\frac{\mu^2}{4\pi}>0.
\end{equation}
\subparagraph{Step 4. Schur complement and expansion of $A(k)^{-1}$.}
Given $\eta\in\mathbb C$ and $g\in QL^2$, consider the equation
$A(k)(\alpha\phi+z)=\eta\phi+g$, where $\alpha\in\mathbb C$ and
$v\in QL^2$. In block form, this yields
\[
 a(k)\alpha+\ell(k)z=\eta,\qquad
 c(k)\alpha+D(k)z=g.
\]
Since $D(k)$ is invertible for sufficiently small $k>0$, the
second equation gives
\[
 z=D(k)^{-1}\bigl(g-c(k)\alpha\bigr).
\]
Substituting this expression into the first equation and
collecting the terms in $\alpha$, we obtain
\[
 \bigl(a(k)-\ell(k)D(k)^{-1}c(k)\bigr)\alpha
 =\eta-\ell(k)D(k)^{-1}g.
\]
The coefficient of $\alpha$ is the Schur complement, denoted
by $S(k)$.

By \eqref{eq:offdiagonal}, both $\ell(k)$ and $c(k)$ are $O(k)$,
and $D(k)^{-1}$ is uniformly bounded. Hence
\[
 \bigl|\ell(k)D(k)^{-1}c(k)\bigr|
 \le
 \|\ell(k)\|_{\mathcal B(QL^2,\mathbb C)}
 \|D(k)^{-1}\|_{\mathcal B(QL^2)}
 \|c(k)\|_{L^2}
 \lesssim k^2.
\]
Combining this estimate with \eqref{eq:a-expansion} yields
\begin{equation}\label{eq:schur}
 S(k)=a(k)-\ell(k)D(k)^{-1}c(k)
     =i\gamma k+O(k^2).
\end{equation}
Since $\gamma>0$, the remainder has absolute value at most
$\gamma k/2$ for sufficiently small $k>0$. Thus
$|S(k)|\ge\gamma k/2$, and
\[
 S(k)^{-1}-\frac{1}{i\gamma k}
 =\frac{i\gamma k-S(k)}{i\gamma k\,S(k)}
 =O(1).
\]
Here the numerator is $O(k^2)$, and the denominator has
absolute value at least $\gamma^2k^2/2$.

Solving for $\alpha$ and substituting into the formula for $v$
gives
\begin{equation}\label{eq:block-inverse}
 A(k)^{-1}=
 \begin{pmatrix}
 S^{-1} & -S^{-1}\ell D^{-1}\\
 -D^{-1}cS^{-1} & D^{-1}+D^{-1}cS^{-1}\ell D^{-1}
 \end{pmatrix},
\end{equation}
where all blocks are evaluated at $k$. Each off-diagonal block
contains one factor of order $k$, which offsets the factor
$S(k)^{-1}=O(k^{-1})$. Both blocks are therefore uniformly
bounded. The correction to $D(k)^{-1}$ in the lower-right block
contains both $c(k)$ and $\ell(k)$, so it is $O(k)$.

It follows that the singular term is the upper-left entry
$(i\gamma k)^{-1}$. Since this entry acts on $\mathbb C\phi$,
its contribution on $L^2$ is $(i\gamma k)^{-1}P$.
This proves \eqref{eq:A-pole}.
\end{proof}

The characterization of the threshold kernel in Step~1 can also
be found in \cite[Lemmas~5--6]{ErdoganSchlag}. The rank-one term
in \eqref{eq:A-pole} is the one appearing in
\cite[Section~2.2, equation~(22)]{ErdoganSchlag}. We have included
the proof to give the bounded $L^2$-operator remainder under
Assumption~A, using the first moment of $V\psi$ in the scalar
Schur complement.

Combining Lemmas \ref{lem:positive} and \ref{lem:zero} gives
\begin{equation}\label{eq:A-global}
 \|A(k)^{-1}\|_{\mathcal B(L^2)}\lesssim
 \begin{cases}k^{-1},&0<k\le1,\\1,&k\ge1.\end{cases}
\end{equation}
Lemma \ref{lem:positive} supplies the uniform bound between the
small-$k$ expansion and $k=1$. We use \eqref{eq:A-global}
to estimate $v$ and \eqref{eq:A-pole} to prove the necessity
of $q\ge4$.

\subsection{Decay of the scattered generalized eigenfunction}
\label{subsec:eigenfunction-decay}

We estimate the spherical average directly through the
inverse $A(k)^{-1}$. Recall from Section~\ref{sec:distorted}
that the free spherical extension of $h\in L^2(\Sph)$ is
\begin{equation}\label{eq:extension}
 E_kh(x)=\int_{\Sph}e^{ikx\cdot\omega}h(\omega)\,d\omega,
 \qquad k>0.
\end{equation}
We first establish the spherical trace estimate and its dual
bound for $E_k$.

\begin{lemma}\label{lem:weighted-trace}
For $k\ge1$, $F\in L^2_1$, and $h\in L^2(\Sph)$, we have
\begin{equation}\label{eq:extension-weight}
 \begin{aligned}
 \|\widehat F(k\,\cdot)\|_{L^2(\Sph)}
 \lesssim k^{-1}\|F\|_{L^2_1},
 \end{aligned}
\end{equation}
and
\begin{align}
    \label{eq:dual-trace}\|E_kh\|_{L^2_{-1}}
 \lesssim k^{-1}\|h\|_{L^2(\Sph)}.
\end{align}
\end{lemma}

\begin{proof}
Let $F\in\mathcal S(\R^3)$. The Fourier multiplier of
$R_0^+(k^2)$ is $(|\xi|^2-k^2-i0)^{-1}$. By Plancherel and
the distributional identity
$\operatorname{Im}(s-i0)^{-1}=\pi\delta_0(s)$, we have
\[
 \operatorname{Im}\ip{R_0^+(k^2)F}{F}
 =\pi\int_{\R^3}
 \delta_0(|\xi|^2-k^2)\,|\widehat F(\xi)|^2\,d\xi.
\]
Writing $\xi=r\omega$ and integrating in $\omega$ gives
\[
 \operatorname{Im}\ip{R_0^+(k^2)F}{F}
 =\pi\int_0^\infty
 \delta_0(r^2-k^2)\,
 \|\widehat F(r\,\cdot)\|_{L^2(\Sph)}^2\,r^2\,dr.
\]
On $r>0$, the only zero of $r^2-k^2$ is $r=k$, where its
derivative is $2k$. Hence
$\delta_0(r^2-k^2)=(2k)^{-1}\delta_0(r-k)$, and the radial
integral gives
\[
 \operatorname{Im}\ip{R_0^+(k^2)F}{F}
 =\frac{\pi k}{2}\|\widehat F(k\,\cdot)\|_{L^2(\Sph)}^2.
\]
On the other hand, \eqref{eq:free-lap} gives
\[
 |\ip{R_0^+(k^2)F}{F}|
 \le\|R_0^+(k^2)F\|_{L^2_{-1}}\|F\|_{L^2_1}
 \lesssim k^{-1}\|F\|_{L^2_1}^2.
\]
These two relations prove the estimate in
\eqref{eq:extension-weight}. Density extends the
restriction map to all $F\in L^2_1$.

 Now we establish the dual estimate. Let $h\in L^2(\Sph)$ and $F\in\mathcal S(\R^3)$.
Substituting \eqref{eq:extension} and interchanging the
integrals gives
\[
 \begin{aligned}
 \int_{\R^3} E_kh(x)\overline{F(x)}\,dx
 &=\int_{\Sph}h(\omega)
   \left(\int_{\R^3}e^{ikx\cdot\omega}
   \overline{F(x)}\,dx\right)d\omega\\
 &=(2\pi)^{3/2}\int_{\Sph}
   h(\omega)\overline{\widehat F(k\omega)}\,d\omega.
 \end{aligned}
\]
Applying Cauchy--Schwarz to this pairing on $\Sph$ and then
using the bound in \eqref{eq:extension-weight}, we obtain
\[
 \left|\int_{\R^3} E_kh(x)\overline{F(x)}\,dx\right|
 \lesssim \|h\|_{L^2(\Sph)}
          \|\widehat F(k\,\cdot)\|_{L^2(\Sph)}
 \lesssim k^{-1}\|h\|_{L^2(\Sph)}\|F\|_{L^2_1}.
\]
Since the dual of $L^2_1$ under this pairing is $L^2_{-1}$,
this proves \eqref{eq:dual-trace}.
\end{proof}

Combining this lemma with the inverse estimates from
Section \ref{subsec:inverse} gives the following bounds for
$v$ and its angular averages.

\begin{proposition}\label{prop:angular}
For every $x\in\R^3$ and $k>0$, we have
\begin{equation}\label{eq:angular}
 \|v(x,k\,\cdot)\|_{L^2(\Sph)}\lesssim\br{x}^{-1}k^{-1}.
\end{equation}
Define the operator $T_k$ by
\[
 T_kh(x)=\int_{\Sph}v(x,k\omega)h(\omega)\,d\omega.
\]
Then
\begin{align}
 |T_kh(x)|\lesssim\br{x}^{-1}k^{-1}\|h\|_{L^2(\Sph)},
 \label{eq:T-pointwise}
\end{align}
and
\begin{align}
     \|T_kh\|_{L^2_{-1}}\lesssim d(k)\|h\|_{L^2(\Sph)},
 \qquad
 d(k)=\begin{cases}k^{-1},&0<k\le1,\\k^{-2},&k>1.
 \end{cases} \label{eq:T-weight}
\end{align}
\end{proposition}

\Needspace{5\baselineskip}
\begin{proof}
We first estimate the spherical average $T_kh$. Since
$\Sph$ has finite measure, $h\in L^1(\Sph)$, and
\[
 \int_{\Sph}\|be^{ik(\cdot)\cdot\omega}h(\omega)\|_{L^2}\,d\omega
 =\|b\|_{L^2}\|h\|_{L^1(\Sph)}<\infty.
\]
Thus this is a Bochner integrable $L^2$-valued function of
$\omega$. Its integral is $bE_kh$. Since $A(k)^{-1}$ is
bounded on $L^2$, we may pass the angular integral through
this inverse. By \eqref{eq:Rb-pointwise}, for each fixed $x$
the explicit kernel $[R_0^+(k^2)bu](x)$ defines a bounded
linear functional of $u\in L^2$. We may also pass the angular
integral through this functional. Applying \eqref{eq:v-rep},
we obtain
\begin{equation}\label{eq:T-representation}
 \begin{aligned}
 T_kh(x)
 &=-\left[R_0^+(k^2)bA(k)^{-1}
       \left(\int_{\Sph}be^{ik(\cdot)\cdot\omega}h(\omega)\,d\omega\right)
       \right](x)\\
 &=-[R_0^+(k^2)bA(k)^{-1}(bE_kh)](x).
 \end{aligned}
\end{equation}

For $0<k\le1$, Cauchy--Schwarz on the sphere gives
\[
 |E_kh(x)|\le(4\pi)^{1/2}\|h\|_{L^2(\Sph)},
 \qquad \|bE_kh\|_{L^2}\le(4\pi)^{1/2}\|b\|_{L^2}\|h\|_{L^2(\Sph)}.
\]
For $k\ge1$, Lemma~\ref{lem:weighted-trace} gives
\[
 \|bE_kh\|_{L^2}
 \le\|\br{\cdot}b\|_{L^\infty}\|E_kh\|_{L^2_{-1}}
 \lesssim k^{-1}\|h\|_{L^2(\Sph)}.
\]
Combining these bounds, and using Lemmas~\ref{lem:positive}
and \ref{lem:zero} for the inverse, we have
\begin{align*}
 \|bE_kh\|_{L^2}&\lesssim\min(1,k^{-1})\|h\|_{L^2(\Sph)},\\
 \|A(k)^{-1}\|_{\mathcal B(L^2)}&\lesssim\max(1,k^{-1}).
\end{align*}
Their product satisfies
\[
 \|A(k)^{-1}(bE_kh)\|_{L^2}\lesssim k^{-1}\|h\|_{L^2(\Sph)},
 \qquad k>0.
\]
Substituting this bound into \eqref{eq:T-representation} and
using \eqref{eq:Rb-pointwise}, we obtain
\[
 |T_kh(x)|\lesssim\br{x}^{-1}k^{-1}\|h\|_{L^2(\Sph)}.
\]
This proves \eqref{eq:T-pointwise}.

For fixed $x,k$, the function $v(x,k\omega)$ is bounded on
$\Sph$ by Theorem~\ref{thm:generalized}. Its $L^2$ norm is
the norm of the functional $h\mapsto T_kh(x)$. More explicitly,
when this norm is nonzero, taking
\[
 h(\omega)=\frac{\overline{v(x,k\omega)}}
                  {\|v(x,k\,\cdot)\|_{L^2(\Sph)}}
\]
gives $\|h\|_{L^2(\Sph)}=1$ and
$T_kh(x)=\|v(x,k\,\cdot)\|_{L^2(\Sph)}$. Hence
\eqref{eq:T-pointwise} proves \eqref{eq:angular}.

For the weighted estimate at $0<k\le1$, integrate the squared
pointwise bound against $\br{x}^{-2}$ to obtain
\[
 \|T_kh\|_{L^2_{-1}}^2
 \lesssim k^{-2}\|h\|_{L^2(\Sph)}^2\int_{\R^3}\br{x}^{-4}\,dx
 \lesssim k^{-2}\|h\|_{L^2(\Sph)}^2.
\]
For $k\ge1$, the free limiting absorption estimate
\eqref{eq:free-lap} gives
\[
 \|R_0^+(k^2)bu\|_{L^2_{-1}}
 \lesssim k^{-1}\|bu\|_{L^2_1}
 \le k^{-1}\|\br{\cdot}b\|_{L^\infty}\|u\|_{L^2}.
\]
Using \eqref{eq:T-representation}, the uniform bound on the
inverse for $k\ge1$, and the dual trace estimate, we conclude
\begin{align*}
 \|T_kh\|_{L^2_{-1}}
 &\lesssim k^{-1}\|A(k)^{-1}(bE_kh)\|_{L^2}\\
 &\lesssim k^{-1}\|bE_kh\|_{L^2}
 \lesssim k^{-2}\|h\|_{L^2(\Sph)}.
\end{align*}
This proves \eqref{eq:T-weight} and completes the proof.
\end{proof}

We next use \eqref{eq:T-weight} to prove the weighted bound
\eqref{eq:framework-majorant}. Let $f\in L^2$ and recall that
\[
 F_k(\omega)=(\FV f)(k\omega).
\]
By polar coordinates and the $L^2$ isometry of $\FV$ on the
absolutely continuous subspace,
\begin{equation}\label{eq:radial-spectral-L2}
 \int_0^\infty
 k^2\|F_k\|_{L^2(\Sph)}^2\,dk
 =\|\FV f\|_{L_\xi^2}^2
 =\|\Pac(H)f\|_{L^2}^2
 \le\|f\|_{L^2}^2.
\end{equation}
Minkowski's integral inequality and \eqref{eq:T-weight} give
\begin{align*}
 \left\|
 \int_0^\infty k^2|T_kF_k(x)|\,dk
 \right\|_{L^2_{-1}}
 &\le
 \int_0^\infty k^2\|T_kF_k\|_{L^2_{-1}}\,dk\\
 &\lesssim_V
 \int_0^\infty k^2d(k)\|F_k\|_{L^2(\Sph)}\,dk\\
 &\le
 \left(\int_0^\infty k^2d(k)^2\,dk\right)^{1/2}
 \left(\int_0^\infty
 k^2\|F_k\|_{L^2(\Sph)}^2\,dk\right)^{1/2}.
\end{align*}
Here the first factor is finite, since
\[
 \int_0^\infty k^2d(k)^2\,dk
 =\int_0^1 1\,dk+\int_1^\infty k^{-2}\,dk
 =2.
\]
Together with \eqref{eq:radial-spectral-L2}, this proves
\[
 \left\|
 \int_0^\infty k^2|T_kF_k(x)|\,dk
 \right\|_{L^2_{-1}}
 \lesssim_V\|f\|_{L^2}.
\]
These calculations may first be performed with the radial
integral restricted to $a<k<b$, where $0<a<b<\infty$.
The bound is independent of $a$ and $b$, so monotone
convergence gives the assertion on $(0,\infty)$.
In particular,
\[
 \int_0^\infty k^2|T_kF_k(x)|\,dk<\infty
 \qquad\text{for almost every }x.
\]

We now justify the multiplier representation
\eqref{eq:framework-multiplier}. Let $m$ be a bounded measurable
function on $[0,\infty)$ and put
$g=\mathcal F^{-1}\FV f$.
First replace $m$ by $m\mathbf 1_{[a,b]}$, where $0<a<b<\infty$.
Then \eqref{eq:framework-multiplier} follows from
Theorem~\ref{thm:dft} by writing
$\varphi(x,\xi)=e^{ix\cdot\xi}+v(x,\xi)$.
As $a\downarrow0$ and $b\uparrow\infty$, the two multipliers
applied to $f$ and $g$ converge in $L^2$.
The scattered integral converges in $L^2_{-1}$ by
\eqref{eq:framework-majorant} and dominated convergence.
Since both limits hold in $L^2_{\mathrm{loc}}$, this proves
\eqref{eq:framework-multiplier} for each bounded $m$.

For $m(k)=e^{-itk^2}$ the scattered integral is $M_2(t)f(x)$.
On the set $X_f$ of Section~\ref{subsec:framework},
dominated convergence gives continuity in $t$, and
\[
 \sup_{t\in\R}|M_2(t)f(x)|
 =\sup_{t\in\mathbb Q}|M_2(t)f(x)|
 \le (2\pi)^{-3/2}
 \int_0^\infty k^2|T_kF_k(x)|\,dk .
\]
The supremum is therefore measurable, and taking the
$L^2_{-1}$ norm proves \eqref{eq:intro-maximal-comparison}.
More generally, for any uniformly bounded family of multipliers
converging almost everywhere in $k$, the same majorant gives
convergence of the scattered integrals at every $x\in X_f$.

\subsection{Sufficiency for the reverse space--time estimate}
\label{subsec:upper}

We prove sufficiency by estimating the plane-wave and scattered
contributions in \eqref{eq:intro-decomposition} separately.

\begin{proof}[Proof of sufficiency in Theorem \ref{thm:main}]
Let $3<p<\infty$, $4\le q<\infty$, and
$4/p+1/q\le3/2$. Then
$0<s_{p,q}<3/2$, so it suffices to prove
\eqref{eq:target} at $s=s_{p,q}$. 

Let $f\in L^2_{\mathrm{ac}}$ with $F=\FV f$ supported in
an annulus
$\{\xi:a\le|\xi|\le b\}$, where $0<a<b<\infty$.
All constants below will be independent of $a$ and $b$.
Let $g=\mathcal F^{-1}F$, where $\mathcal F$ is the free
Fourier transform. Substituting
$\varphi(x,\xi)=e^{ix\cdot\xi}+v(x,\xi)$ into
\eqref{eq:dft}, we obtain
\begin{align}
 e^{-itH}f(x)
 &=(2\pi)^{-3/2}\int_{\R^3}e^{-it|\xi|^2+ix\cdot\xi}F(\xi)\,d\xi
   +(2\pi)^{-3/2}\int_{\R^3}e^{-it|\xi|^2}v(x,\xi)F(\xi)\,d\xi
   \notag\\
 &=:M_1(t)f(x)+M_2(t)f(x).
 \label{eq:M1M2}
\end{align}
\subparagraph{For $M_1(t)$.}
By definition, $M_1(t)f=e^{it\Delta}g$. Since
\[
 \frac4p+\frac1q\le\frac32,
\]
Theorem \ref{thm:free} applies. Together with
\eqref{eq:norm-compare}, we obtain
\begin{equation}\label{eq:M1-est}
 \|M_1(t)f\|_{L_x^pL_t^q}
 \lesssim\|g\|_{\dot H^{s_{p,q}}}
 =\||\xi|^{s_{p,q}}\FV f\|_{L^2}
 \lesssim\|f\|_{H^{s_{p,q}}}.
\end{equation}

\subparagraph{For $M_2(t)$.}
We compute the time Fourier transform of the scattered term.
Write $F_k(\omega)=F(k\omega)$ for $k>0$, $\omega\in\Sph$.
By polar coordinates and the definition of $T_k$,
\begin{equation}\label{eq:radial-M2}
 M_2(t)f(x)=(2\pi)^{-3/2}\int_0^\infty e^{-itk^2}k^2T_kF_k(x)\,dk.
\end{equation}
Fix $x$ and set $E=k^2$, so $dk=dE/(2\sqrt E)$. Changing variables to $E=k^2$ in \eqref{eq:radial-M2}
gives
\[
 M_2(t)f(x)
 =\frac{1}{2(2\pi)^{3/2}}
 \int_0^\infty e^{-itE}\sqrt E\,
 T_{\sqrt E}F_{\sqrt E}(x)\,dE.
\]
By the annular support of $F$ and \eqref{eq:T-pointwise},
the amplitude belongs to $L^2(dE)$ and is supported in
$[a^2,b^2]$. Set $\alpha=\frac12-\frac1q$. The phase
$e^{-itE}$ corresponds to time frequency $-E$, so
$|D_t|^\alpha$ acts by multiplication by $E^\alpha$
in this integral. Plancherel's theorem and the substitution
$E=k^2$ then give
\begin{align}
 \bigl\||D_t|^\alpha M_2(\cdot)f(x)\bigr\|_{L_t^2}^2
 &=\frac{1}{16\pi^2}\int_0^\infty
 E^{2\alpha+1}|T_{\sqrt E}F_{\sqrt E}(x)|^2\,dE
 \notag\\
 &=\frac{1}{8\pi^2}\int_0^\infty
 k^{4\alpha+3}|T_kF_k(x)|^2\,dk.
 \label{eq:time-Plancherel}
\end{align}
Here the last equality uses $dE=2k\,dk$.
Since $4\alpha+3=5-4/q$, the time Sobolev embedding
\eqref{eq:time-Sobolev-2} and Proposition \ref{prop:angular}
yield
\begin{align}
 \|M_2(\cdot)f(x)\|_{L_t^q}^2
 &\lesssim\int_0^\infty
 k^{5-4/q}|T_kF_k(x)|^2\,dk\notag\\
 &\lesssim\br{x}^{-2}\int_0^\infty
 k^{3-4/q}\|F_k\|_{L^2(\Sph)}^2\,dk\notag\\
 &=\br{x}^{-2}\int_0^\infty
 k^{1-4/q}\|F_k\|_{L^2(\Sph)}^2k^2\,dk.
 \label{eq:M2-est-point}
\end{align}
The second inequality is \eqref{eq:T-pointwise} applied to $F_k$.

Since $q\ge4$, the radial weight in \eqref{eq:M2-est-point}
satisfies $k^{1-4/q}\le\br{k}^{1-4/q}$, with both weights
equal to $1$ at $q=4$. Taking the square root of
\eqref{eq:M2-est-point} and returning to $\xi=k\omega$, we obtain
\[
 \|M_2(\cdot)f(x)\|_{L_t^q}
 \lesssim \br{x}^{-1}
 \bigl\|\br{\xi}^{1/2-2/q}\FV f\bigr\|_{L^2}.
\]
Since $p>3$, we have $\br{x}^{-1}\in L^p(\R^3)$.
Taking the $L_x^p$ norm and applying \eqref{eq:norm-compare}
yields
\begin{equation}\label{eq:M2-est}
 \|M_2(t)f\|_{L_x^pL_t^q}
 \lesssim \|f\|_{H^{1/2-2/q}}.
\end{equation}
The scattered term is therefore controlled by
$\|f\|_{H^{s_{p,q}}}$, since
\[
 s_{p,q}-\left(\frac12-\frac2q\right)=1-\frac3p>0.
\]
Combining this bound with \eqref{eq:M1-est} proves
\eqref{eq:target} for the truncated data, with a constant
independent of the truncation annulus.

Finally, we extend the preceding estimates to arbitrary $f\in H^{s_{p,q}}$.
Put
\[
 f_j=\FV^*\bigl({\bf1}_{\{j^{-1}\le|\xi|\le j\}}\FV f\bigr),
 \qquad j\ge2.
\]
By dominated convergence and \eqref{eq:norm-compare},
\[
 f_j\longrightarrow\Pac(H)f\quad\text{in }H^{s_{p,q}}.
\]
The bound for spectrally truncated data is uniform in the
truncation annulus, so it applies to $f_j-f_\ell$. Since
$f_j\to\Pac(H)f$ in $H^{s_{p,q}}$,
\[
 \|e^{-itH}(f_j-f_\ell)\|_{L_x^pL_t^q}
 \lesssim \|f_j-f_\ell\|_{H^{s_{p,q}}}
 \longrightarrow 0
 \qquad (j,\ell\to\infty).
\]
Hence $e^{-itH}f_j$ converges to some $u$ in $L_x^pL_t^q$.
By unitarity,
\[
 \sup_{t\in\R}
 \|e^{-itH}f_j-e^{-itH}\Pac(H)f\|_{L^2}
 =\|f_j-\Pac(H)f\|_{L^2}
 \longrightarrow0.
\]
The two convergences give the same distributional limit, so
$u=e^{-itH}\Pac(H)f$.

The spectral truncation and \eqref{eq:norm-compare} give
$\|f_j\|_{H^{s_{p,q}}}\lesssim\|f\|_{H^{s_{p,q}}}$
uniformly in $j$. Passing to the limit in the estimate for
$e^{-itH}f_j$ therefore proves \eqref{eq:target} at
$s=s_{p,q}$. The bound for $s\ge s_{p,q}$ follows from
the inclusion $H^s\subset H^{s_{p,q}}$.
\end{proof}

\subsection{The necessary condition on the time exponent}
\label{subsec:time-necessity}

To prove the necessity of $q\ge4$, we construct low-frequency
data using the resonance profile. We first convert
\eqref{eq:A-pole} into a uniform asymptotic formula for the
generalized eigenfunction.

\begin{lemma}\label{lem:low-profile}
With $\psi,\mu,\gamma$ defined in Lemma \ref{lem:zero},
\begin{equation}\label{eq:low-profile}
 \sup_{x\in\R^3,\,\omega\in\Sph}
 \left|kv(x,k\omega)-\frac{\mu}{i\gamma}\psi(x)\right|
 \lesssim_V k,\qquad 0<k\le k_0,
\end{equation}
for some $k_0>0$. The same bound holds with $v$ replaced by $\varphi$.
\end{lemma}

\begin{proof}
Substituting
\[
 kA(k)^{-1}=\frac{1}{i\gamma}P+O_{\mathcal B(L^2)}(k)
\]
from \eqref{eq:A-pole} into \eqref{eq:v-rep} gives
\[
 kv(x,k\omega)
 =-\frac{\ip{be^{ik(\cdot)\cdot\omega}}{\phi}}{i\gamma}
   [R_0^+(k^2)b\phi](x)+O(k).
\]
The remainder is uniform in $x$ and $\omega$. Indeed, the
input $be^{ikx\cdot\omega}$ has $L^2$ norm $\|b\|_{L^2}$,
and \eqref{eq:Rb-pointwise} bounds $R_0^+(k^2)b$ uniformly
from $L^2$ to $L^\infty$.

Since $\phi$ is real and $\mu=\int_{\R^3}b(y)\phi(y)\,dy$,
the first-moment bound in \eqref{eq:source-moment}, applied
with $h=\phi$, gives
\[
 \left|\ip{be^{ik(\cdot)\cdot\omega}}{\phi}-\mu\right|
 \le k\int_{\R^3}|y|\,|b(y)\phi(y)|\,dy
 \lesssim k,
\]
uniformly in $\omega$. For the spatial factor, the free
resolvent kernel and the inequality $|e^{ikr}-1|\le kr$
give
\[
 \begin{aligned}
 \bigl|[(R_0^+(k^2)-G_0)b\phi](x)\bigr|
 &\le \frac{1}{4\pi}\int_{\R^3}
 \frac{|e^{ik|x-y|}-1|}{|x-y|}\,|b(y)\phi(y)|\,dy\\
 &\le \frac{k}{4\pi}\|b\phi\|_{L^1}.
 \end{aligned}
\]
Thus the scalar factor tends to $\mu$, and the spatial
factor tends to $G_0b\phi=-\psi$. Since the spatial factor
is uniformly bounded, the two estimates yield
\[
 kv(x,k\omega)=\frac{\mu}{i\gamma}\psi(x)+O(k)
\]
uniformly in $x$ and $\omega$. Finally,
$\varphi(x,k\omega)=e^{ikx\cdot\omega}+v(x,k\omega)$, and
the added term $ke^{ikx\cdot\omega}$ has absolute value $k$.
The same $O(k)$ estimate therefore holds for $k\varphi(x,k\omega)$.
\end{proof}

Now we prove the necessity of $q\ge4$ in Theorem \ref{thm:main}.
\begin{proof}[Proof of the necessity of $q\ge4$ in Theorem \ref{thm:main}]
Fix $s\ge0$ and choose a nonnegative, nonzero
$\eta\in C_c^\infty((1,2))$. For $0<\varepsilon<1/2$, let
$f_\varepsilon\in\Pac(H)L^2$ be given by
\begin{equation}\label{eq:low-packet}
 (\FV f_\varepsilon)(k\omega)
 =\varepsilon^{-3/2}\eta(k/\varepsilon).
\end{equation}
By unitarity of the distorted Fourier transform and the
substitution $k=\varepsilon r$,
\[
 \|f_\varepsilon\|_{L^2}^2
 =4\pi\varepsilon^{-3}\int_\varepsilon^{2\varepsilon}
   \eta(k/\varepsilon)^2 k^2\,dk
 =4\pi\int_1^2\eta(r)^2r^2\,dr.
\]
On the support of $\FV f_\varepsilon$, we have $k\le2\varepsilon$.
Since $H$ acts as multiplication by $k^2$ under $\FV$, it
follows that $f_\varepsilon\in D(H)$ and
\begin{equation}\label{eq:low-packet-norm}
 \|Hf_\varepsilon\|_{L^2}
 \le 4\varepsilon^2\|f_\varepsilon\|_{L^2}
 \lesssim\varepsilon^2.
\end{equation}

By Lemma~\ref{lem:low-profile}, we can write
\[
 k\varphi(x,k\omega)=\frac{\mu}{i\gamma}\psi(x)+r_k(x,\omega),
 \qquad
 \sup_{x,\omega}|r_k(x,\omega)|\longrightarrow0
 \quad\text{as }k\downarrow0.
\]
Inserting this expansion into \eqref{eq:dft}, we obtain
\begin{align}\label{eq:low-evolution}
 e^{-itH}f_\varepsilon(x)
 =\frac{2 (2\pi)^{-1/2}\mu}{i\gamma}\,
  \varepsilon^{1/2}\psi(x)
  \int_1^2 e^{-i\varepsilon^2tr^2}r\eta(r)\,dr
  +R_\varepsilon(x,t),
\end{align}
where
\[
 R_\varepsilon(x,t)=(2\pi)^{-3/2}\varepsilon^{1/2}
 \int_1^2 e^{-i\varepsilon^2tr^2}r\eta(r)
 \left(\int_{\Sph} r_{\varepsilon r}(x,\omega)\,d\omega\right)dr.
\]
It satisfies
\[
 \sup_{x,t}|R_\varepsilon(x,t)|
 \le 2(2\pi)^{-1/2} \,\varepsilon^{1/2}
 \left(\int_1^2r\eta(r)\,dr\right)
 \sup_{\varepsilon\le k\le2\varepsilon}
 \sup_{x,\omega}|r_k(x,\omega)|
 =o(\varepsilon^{1/2}).
\]

Set $I_\varepsilon=(0,\frac{\pi}{12}\varepsilon^{-2})$.
For $t\in I_\varepsilon$ and $1<r<2$, we have
$\cos(\varepsilon^2tr^2)\ge1/2$. Since $\eta\ge0$, 
$$\bigg|\int_1^2 e^{-i\varepsilon^2tr^2 }r\eta(r)\,dr\bigg|\ge \int_1^2\cos(\varepsilon^2tr^2)r\eta (r)\,dr\ge\frac12\int_1^2r\eta(r)\,dr>0.$$
Choose a fixed ball $B_*$
with $\|\psi\|_{L^1(B_*)}>0$. The reverse triangle inequality
gives, for $t\in I_\varepsilon$,
\[
 \begin{aligned}
 \|e^{-itH}f_\varepsilon\|_{L^1(B_*)}
 \ge
 \left|\frac{2(2\pi)^{-1/2}\mu}{i\gamma}\right|
 \frac{\varepsilon^{1/2}}{2}
 \left(\int_1^2r\eta(r)\,dr\right)
 \|\psi\|_{L^1(B_*)}- |B_*|\sup_{x,t}|R_\varepsilon(x,t)|.
 \end{aligned}
\]
The first term is a positive constant times $\varepsilon^{1/2}$,
while the error is $o(\varepsilon^{1/2})$. Thus there exists
$c_1>0$ such that, for all sufficiently small $\varepsilon$,
\begin{equation}\label{eq:low-L1}
 \|e^{-itH}f_\varepsilon\|_{L^1(B_*)}
 \ge c_1\varepsilon^{1/2},
 \qquad t\in I_\varepsilon.
\end{equation}

To obtain a uniform bound in $H^s$, we truncate the free
Fourier transform of $f_\varepsilon$ at a fixed radius.
The expansion \eqref{eq:low-evolution} at $t=0$ gives
$\|f_\varepsilon\|_{L^\infty}\lesssim\varepsilon^{1/2}$, since
$\psi$ is bounded. Together with \eqref{eq:low-packet-norm},
we have
\[
 \|\Delta f_\varepsilon\|_{L^2}
 \le \|Hf_\varepsilon\|_{L^2}+\|V\|_{L^2}\|f_\varepsilon\|_{L^\infty}
 \lesssim\varepsilon^{1/2}.
\]
For $K\ge1$, define
$\widehat{\widetilde f_\varepsilon}
=\mathbf 1_{\{|\xi|\le K\}}\widehat f_\varepsilon$. Then we have
\begin{equation}\label{eq:free-low-sobolev}
    \|\widetilde f_\varepsilon\|_{H^s}
 \le \br{K}^{s}\|f_\varepsilon\|_{L^2}
 \lesssim \br{K}^{s},
\end{equation}
and
\begin{equation}\label{eq:free-low-project}
 \begin{aligned}
 \|\widetilde f_\varepsilon-f_\varepsilon\|_{L^2}^2
 =\int_{|\xi|>K}|\widehat f_\varepsilon(\xi)|^2\,d\xi\le K^{-4}\int_{\R^3}|\xi|^4
       |\widehat f_\varepsilon(\xi)|^2\,d\xi
 =K^{-4}\|\Delta f_\varepsilon\|_{L^2}^2
 \lesssim K^{-4}\varepsilon.
 \end{aligned}
\end{equation}
As $\Pac(H)f_\varepsilon=f_\varepsilon$, unitarity and
Cauchy--Schwarz on $B_*$ give
\[
 \begin{aligned}
 \|e^{-itH}\Pac(H)\widetilde f_\varepsilon
       -e^{-itH}f_\varepsilon\|_{L^1(B_*)}
 \le |B_*|^{1/2}
 \|\Pac(H)(\widetilde f_\varepsilon-f_\varepsilon)\|_{L^2}\le C|B_*|^{1/2}K^{-2}\varepsilon^{1/2}.
 \end{aligned}
\]
Choose $K\ge1$, independently of $\varepsilon$, so that
$C|B_*|^{1/2}K^{-2}\le c_1/2$. By the reverse triangle
inequality, the lower bound \eqref{eq:low-L1} and the
preceding error estimate give, for $t\in I_\varepsilon$,
\begin{equation}\label{eq:low-packet-final}
 \begin{aligned}
 \|e^{-itH}\Pac(H)\widetilde f_\varepsilon\|_{L^1(B_*)}
 &\ge \|e^{-itH}f_\varepsilon\|_{L^1(B_*)}-\|e^{-itH}\Pac(H)\widetilde f_\varepsilon
            -e^{-itH}f_\varepsilon\|_{L^1(B_*)}\\
 &\ge c_1\varepsilon^{1/2}
       -C|B_*|^{1/2}K^{-2}\varepsilon^{1/2}\\
 &\ge \frac{c_1}{2}\varepsilon^{1/2}.
 \end{aligned}
\end{equation}

Finally, Minkowski's inequality followed by H\"older's
inequality gives
\[
 \begin{aligned}
 \left\|\int_{B_*}|u(x,t)|\,dx\right\|_{L_t^q(I_\varepsilon)}
 \le \int_{B_*}\|u(x,\cdot)\|_{L_t^q(I_\varepsilon)}\,dx\le |B_*|^{1-1/p}\|u\|_{L_x^pL_t^q}.
 \end{aligned}
\]
Applying this to $u=e^{-itH}\Pac(H)\widetilde f_\varepsilon$
and using \eqref{eq:low-packet-final}, we obtain
\begin{equation}\label{eq:q-necessary}
 \|e^{-itH}\Pac(H)\widetilde f_\varepsilon\|_{L_x^pL_t^q}
 \gtrsim \varepsilon^{1/2}|I_\varepsilon|^{1/q}
 \sim \varepsilon^{1/2-2/q}.
\end{equation}
If $q<4$, the right-hand side diverges as $\varepsilon\downarrow0$,
whereas \eqref{eq:free-low-sobolev} bounds
$\|\widetilde f_\varepsilon\|_{H^s}$ uniformly in $\varepsilon$
for the fixed $K$. This contradicts \eqref{eq:target} and proves
$q\ge4$.
\end{proof}

\subsection{Spatial translation and the free necessary conditions}
\label{subsec:translation}

It remains to prove that $4/p+1/q\le3/2$ and $s\ge s_{p,q}$.
To recover both conditions, we translate the initial data
away from the potential and pass to the free evolution.
Since the translated resonance term tends to zero locally,
the same argument also gives necessity in
Theorem~\ref{thm:endpoint}.

\begin{lemma}\label{lem:translate}
Let $H$ satisfy Assumption A, let $3<p<\infty$,
$2\le q<\infty$, and $s\ge0$. If either \eqref{eq:target}
or \eqref{eq:corrected-general} holds for all $f\in H^s$,
then
\begin{equation}\label{eq:free-transfer}
 \|e^{it\Delta}g\|_{L_x^pL_t^q}
 \lesssim\|g\|_{H^s},\qquad g\in\mathcal S(\R^3).
\end{equation}
Consequently,
\begin{equation}\label{eq:free-necessary}
 \frac4p+\frac1q\le\frac32,\qquad 0\le s_{p,q}\le s.
\end{equation}
\end{lemma}

\begin{proof}
Fix $g\in\mathcal S(\R^3)$. For $y\in\R^3$, write
$\tau_yg(x)=g(x-y)$. Since translation is unitary on $L^2$
and preserves the ordinary $H^s$ norm, the assumed estimate
applies to $\tau_yg$ with a bound independent of $y$.
Conjugating the evolution by this translation gives
\[
 H_y:=\tau_{-y}H\tau_y=-\Delta+V(\cdot+y),\qquad
 e^{-itH_y}=\tau_{-y}e^{-itH}\tau_y.
\]
We first show that this translated evolution converges to
the free evolution on every bounded time interval. Since
$V$ is bounded, Duhamel's formula gives
\[
 e^{-itH_y}g-e^{it\Delta}g
 =-i\int_0^t e^{-i(t-r)H_y}V(\cdot+y)e^{ir\Delta}g\,dr.
\]
Thus, for every $T>0$, unitarity yields
\[
 \sup_{|t|\le T}\|e^{-itH_y}g-e^{it\Delta}g\|_{L^2}
 \le\int_{-T}^T\|V(\cdot+y)e^{ir\Delta}g\|_{L^2}\,dr.
\]
For each fixed $r$, the decay of $V$ gives
$V(x+y)\to0$ for almost every $x$ as $|y|\to\infty$.
Moreover,
\[
 |V(x+y)e^{ir\Delta}g(x)|^2
 \le\|V\|_{L^\infty}^2|e^{ir\Delta}g(x)|^2.
\]
Dominated convergence in $x$ therefore gives
$\|V(\cdot+y)e^{ir\Delta}g\|_{L^2}\to0$. This norm is at most
$\|V\|_{L^\infty}\|g\|_{L^2}$, uniformly in $r$ and $y$.
Applying dominated convergence to the integral in $r$, we obtain
\begin{equation}\label{eq:translated-group}
 \sup_{|t|\le T}\|e^{-itH_y}g-e^{it\Delta}g\|_{L^2}
 \longrightarrow0,\qquad |y|\to\infty.
\end{equation}

The estimate under consideration contains $\Pac(H)$, so we
next verify that the bound-state part disappears under the
same translation. Since $V_-\in L^{3/2}$, the
Cwikel--Lieb--Rozenblum bound \cite{FrankCLR} gives finitely
many negative eigenvalues, counting multiplicity. There are
no nonnegative eigenvalues or singular continuous spectrum
under Assumption A. Hence $P_b(H)=I-\Pac(H)$ has finite rank.
Let $e_1,\ldots,e_m$ be an orthonormal basis of its range.
For each $j$, Plancherel gives
\[
 \ip{\tau_yg}{e_j}
 =\int_{\R^3}e^{-iy\cdot\xi}\widehat g(\xi)
                     \overline{\widehat e_j(\xi)}\,d\xi.
\]
The integrand without the exponential belongs to $L^1$ by
Cauchy--Schwarz. The Riemann--Lebesgue lemma therefore implies
$\ip{\tau_yg}{e_j}\to0$, and consequently
\[
 \|P_b(H)\tau_yg\|_{L^2}^2
 =\sum_{j=1}^m|\ip{\tau_yg}{e_j}|^2\longrightarrow0.
\]
Using \eqref{eq:translated-group}, we now have
\begin{align*}
 &\sup_{|t|\le T}
 \|\tau_{-y}e^{-itH}\Pac(H)\tau_yg-e^{it\Delta}g\|_{L^2}\\
 &\quad\le\sup_{|t|\le T}
          \|e^{-itH_y}g-e^{it\Delta}g\|_{L^2}
          +\|P_b(H)\tau_yg\|_{L^2}
 \longrightarrow0.
\end{align*}
Thus
\begin{equation}\label{eq:translated-ac}
 \tau_{-y}e^{-itH}\Pac(H)\tau_yg
 \longrightarrow e^{it\Delta}g
 \quad\text{in }L^\infty([-T,T],L^2_x).
\end{equation}

For the corrected estimate, we also need to control the
translated resonance term. Recall the definition of $a_f$
in \eqref{eq:angular-mean}. Cauchy--Schwarz on $\Sph$ gives
\begin{equation}\label{eq:mean-bound}
 \int_0^\infty k^2|a_f(k)|^2\,dk
 \le4\pi\int_0^\infty k^2\|(\FV f)(k\,\cdot)\|_{L^2(\Sph)}^2\,dk
 =4\pi\|\Pac(H)f\|_{L^2}^2.
\end{equation}
Applying Cauchy--Schwarz in \eqref{eq:lambda} and using
\eqref{eq:mean-bound}, we obtain
\begin{equation}\label{eq:lambda-infinity}
 \|\Lambda_f\|_{L_t^\infty}
 \le \frac{4\pi}{(2\pi)^{3/2}|\mu|}
 \|\chi\|_{L^2(0,\infty)}
 \left(\int_0^\infty k^2|a_f(k)|^2\,dk\right)^{1/2}
 \le \frac{2\sqrt{2}}{|\mu|}
 \|\chi\|_{L^2(0,\infty)}\|f\|_{L^2}.
\end{equation}
Since $|\psi(x)|\lesssim\br{x}^{-1}$ and
$\|\tau_yg\|_{L^2}=\|g\|_{L^2}$, it follows that, for every fixed ball $B$,
\[
 \sup_{x\in B,\,t\in\R}
 |\psi(x+y)\Lambda_{\tau_yg}(t)|
 \lesssim\sup_{x\in B}\br{x+y}^{-1}\|g\|_{L^2}
 \longrightarrow0.
\]
Combining this bound with \eqref{eq:translated-ac}, we see
that the translated corrected evolution also converges to
$e^{it\Delta}g$ in $L^2(B\times[-T,T])$.

We can now pass the assumed mixed-norm estimate to this limit.
Choose a sequence $y_n$ with $|y_n|\to\infty$. The local $L^2$ convergence
just proved gives, after taking a diagonal subsequence over
$B(0,n)\times[-n,n]$, $n\ge1$, almost everywhere
convergence on $\R^3\times\R$. Applying the assumed estimate
to $\tau_yg$ and translating the spatial variable back leaves
its mixed norm unchanged. Its right-hand side is
$C\|\tau_yg\|_{H^s}=C\|g\|_{H^s}$.
Fatou's lemma, first in $t$ and then in $x$, therefore gives
\eqref{eq:free-transfer}. This proves the passage to the free
estimate for either of the two assumed bounds.

It remains to derive \eqref{eq:free-necessary} from
\eqref{eq:free-transfer}. We begin with the restrictions on
$s_{p,q}$. Take a nonzero $g\in\mathcal S$ with $\widehat g$
supported in $\{1<|\xi|<2\}$, and set
$g_\lambda(x)=\lambda^{3/2}g(\lambda x)$. Changing variables
in the space and time norms gives
\[
 \|e^{it\Delta}g_\lambda\|_{L_x^pL_t^q}
 =\lambda^{s_{p,q}}\|e^{it\Delta}g\|_{L_x^pL_t^q}.
\]
The norm on the right is finite by \eqref{eq:free-transfer}
and strictly positive. On the other hand,
\[
 \|g_\lambda\|_{H^s}^2
 =\int_{\R^3}\br{\lambda\xi}^{2s}|\widehat g(\xi)|^2\,d\xi
 \sim_g\begin{cases}
 1,&0<\lambda\le1,\\
 \lambda^{2s},&\lambda\ge1.
 \end{cases}
\]
Substituting $g_\lambda$ into \eqref{eq:free-transfer} and
letting $\lambda\downarrow0$ gives $s_{p,q}\ge0$.
Letting $\lambda\to\infty$ gives $s_{p,q}\le s$.

To obtain the remaining restriction on $p$ and $q$, we
concentrate the Fourier support near a fixed nonzero frequency.
Choose a nonnegative, nonzero $\eta\in C_c^\infty(B(0,1))$,
write $e_1=(1,0,0)$, and for $0<\rho<1/4$ define
\[
 \widehat g_\rho(\xi)=\rho^{-3/2}
                     \eta\bigl((\xi-e_1)/\rho\bigr).
\]
Its support lies in a fixed annulus. Changing variables to
$\xi=e_1+\rho\zeta$, we have
\[
 \|g_\rho\|_{H^s}^2
 =\int_{\R^3}\br{e_1+\rho\zeta}^{2s}|\eta(\zeta)|^2\,d\zeta
 \lesssim_{s,\eta}1,
\]
and the free evolution is
\[
 e^{it\Delta}g_\rho(x)
 =(2\pi)^{-3/2}\rho^{3/2}e^{i(x_1-t)}
 \int_{\R^3}e^{i\rho(x-2te_1)\cdot\zeta-it\rho^2|\zeta|^2}
          \eta(\zeta)\,d\zeta.
\]
Choose $c>0$ sufficiently small that $(\sqrt3+1)c\le\pi/3$.
If
\[
 0<t<c\rho^{-2},\qquad
 |x_1-2t|\le c\rho^{-1},\qquad
 |x_2|,|x_3|\le c\rho^{-1},
\]
then, for $\zeta\in\operatorname{supp}\eta$,
\[
 |\rho(x-2te_1)\cdot\zeta-t\rho^2|\zeta|^2|
 \le\rho|x-2te_1||\zeta|+t\rho^2|\zeta|^2
 \le(\sqrt3+1)c\le\pi/3.
\]
Since $\eta\ge0$, taking the real part of the integral yields
\[
 |e^{it\Delta}g_\rho(x)|
 \ge\frac{\rho^{3/2}}{2(2\pi)^{3/2}}
       \int_{\R^3}\eta(\zeta)\,d\zeta
 =c_\eta\rho^{3/2},
\]
where $c_\eta>0$.

To take the time norm first, fix $x$ in the region
\[
 \frac c2\rho^{-2}<x_1<c\rho^{-2},\qquad
 |x_2|,|x_3|<c\rho^{-1}.
\]
For every such $x$, the interval $|t-x_1/2|<c/(4\rho)$
lies in $(0,c\rho^{-2})$ and satisfies
$|x_1-2t|<c/(2\rho)$. Its length is $c/(2\rho)$.
The preceding lower bound therefore implies
\[
 \|e^{it\Delta}g_\rho(x)\|_{L_t^q}
 \ge c_\eta\rho^{3/2}\left(\frac{c}{2\rho}\right)^{1/q}
 \gtrsim_{q,\eta}\rho^{3/2-1/q}.
\]
The spatial region has measure
$\frac c2\rho^{-2}(2c\rho^{-1})^2=2c^3\rho^{-4}$.
Taking the $L_x^p$ norm on this region gives
\[
 \|e^{it\Delta}g_\rho\|_{L_x^pL_t^q}
 \gtrsim_{p,q,\eta}\rho^{3/2-1/q-4/p}.
\]
If $3/2-1/q-4/p<0$, this lower bound tends to infinity as
$\rho\downarrow0$, whereas \eqref{eq:free-transfer} and the
uniform $H^s$ bound keep the left-hand side bounded.
Hence $4/p+1/q\le3/2$. Together with the two scaling
restrictions, this proves \eqref{eq:free-necessary}.
\end{proof}

By Lemma~\ref{lem:translate}, \eqref{eq:target} implies
$4/p+1/q\le3/2$ and $s\ge s_{p,q}$.
Together with $q\ge4$ from Section~\ref{subsec:time-necessity},
this proves the necessity of \eqref{eq:range} and completes
the proof of Theorem~\ref{thm:main}.

\section{Proof of Theorem \ref{thm:endpoint}}\label{sec:endpoint}

In Section~\ref{subsec:time-necessity}, we used the leading term
of $k\varphi(x,k\omega)$ to prove the necessity of $q\ge4$.
We now subtract the corresponding term from $M_2(t)f$ and
estimate the difference throughout the range \eqref{eq:corrected-range}. For this purpose, we
will use the quantitative remainder estimate in Lemma~\ref{lem:low-profile}.

\subsection{An estimate for the difference on each energy sphere}

Recall that $b\phi=V\psi$ and $\phi$ is real-valued. With the
notation of Lemma~\ref{lem:zero}, we have
\[
 \mu=\int_{\R^3}b(y)\phi(y)\,dy
     =\int_{\R^3}V(y)\psi(y)\,dy,\qquad
 \gamma=\frac{\mu^2}{4\pi},\qquad
 \frac{\mu}{i\gamma}=\frac{4\pi}{i\mu}.
\]
For $k>0$ and $h\in L^2(\Sph)$, put
\begin{equation}\label{eq:B-def}
 B_kh(x)=T_kh(x)-\frac{\mu\chi(k)}{i\gamma k}\psi(x)
                   \int_{\Sph}h(\omega)\,d\omega.
\end{equation}
By \eqref{eq:angular-mean}, \eqref{eq:lambda} and
\eqref{eq:radial-M2}, for $f$ with annular spectral support,
\begin{equation}\label{eq:B-rep}
 M_2(t)f(x)-\psi(x)\Lambda_f(t)
 =(2\pi)^{-3/2}\int_0^\infty e^{-itk^2}k^2B_kF_k(x)\,dk,
\end{equation}
where $F_k(\omega)=(\FV f)(k\omega)$ as before. We first
establish the following estimate for $B_k$.

\begin{lemma}\label{lem:B}
Let $3<p<\infty$. For every $k>0$ and $h\in L^2(\Sph)$, we have
\begin{equation}\label{eq:B-p}
 \|B_kh\|_{L^p}\lesssim_p k^{-3/p}\|h\|_{L^2(\Sph)}.
\end{equation}
\end{lemma}

\begin{proof}
By \eqref{eq:T-pointwise}, the bound
$|\psi(x)|\lesssim\br{x}^{-1}$ and the Cauchy--Schwarz inequality,
we obtain
\begin{align}
 |B_kh(x)|
 &\le |T_kh(x)|+\frac{|\mu|\chi(k)}{\gamma k}|\psi(x)|
                      \int_{\Sph}|h(\omega)|\,d\omega\notag\\
 &\lesssim k^{-1}\br{x}^{-1}\|h\|_{L^2(\Sph)},\qquad k>0.
 \label{eq:B-far}
\end{align}
In particular, for $k\ge1$, since $\br{x}^{-1}\in L^p(\R^3)$,
\[
 \|B_kh\|_{L^p}\lesssim_p k^{-1}\|h\|_{L^2(\Sph)}
 \le k^{-3/p}\|h\|_{L^2(\Sph)}.
\]

Now let $0<k\le1$. By Lemma~\ref{lem:low-profile},
we have
\[
 kv(x,k\omega)=\frac{\mu}{i\gamma}\psi(x)+O(k)
\]
uniformly in $x$ and $\omega$. Thus there exists $0<k_0<1/2$
such that for $0<k\le k_0$,
\[
 \sup_{x\in\R^3,\,\omega\in\Sph}
 \left|v(x,k\omega)-\frac{\mu}{i\gamma k}\psi(x)\right|
 \lesssim 1.
\]
Since $\chi(k)=1$ in this range, it follows from
\eqref{eq:B-def} that
\begin{align*}
 |B_kh(x)|
 &=\left|\int_{\Sph}
 \left(v(x,k\omega)-\frac{\mu}{i\gamma k}\psi(x)\right)
 h(\omega)\,d\omega\right|\\
 &\lesssim\int_{\Sph}|h(\omega)|\,d\omega
 \le(4\pi)^{1/2}\|h\|_{L^2(\Sph)}.
\end{align*}
For $k_0<k\le1$, the same bound follows from \eqref{eq:B-far}
since $k^{-1}\le k_0^{-1}$. Combining the two estimates gives
\begin{equation}\label{eq:B-min}
 |B_kh(x)|\lesssim
 \min\left\{1,\frac{1}{k\br{x}}\right\}\|h\|_{L^2(\Sph)},
 \qquad 0<k\le1.
\end{equation}

We split the integral of $|B_kh(x)|^p$ into two parts.
On the region $|x|\le k^{-1}$, the first bound in
\eqref{eq:B-min} gives
\[
 \int_{|x|\le k^{-1}}|B_kh(x)|^p\,dx
 \lesssim\|h\|_{L^2(\Sph)}^p\int_{|x|\le k^{-1}}dx
 =\frac{4\pi}{3}k^{-3}\|h\|_{L^2(\Sph)}^p.
\]
On the complementary region, we use the second bound in
\eqref{eq:B-min} to obtain
\begin{align*}
 \int_{|x|>k^{-1}}|B_kh(x)|^p\,dx
 &\lesssim k^{-p}\|h\|_{L^2(\Sph)}^p
              \int_{|x|>k^{-1}}|x|^{-p}\,dx\\
 &=4\pi k^{-p}\|h\|_{L^2(\Sph)}^p
                   \int_{k^{-1}}^\infty r^{2-p}\,dr\\
 &=\frac{4\pi}{p-3}k^{-3}\|h\|_{L^2(\Sph)}^p.
\end{align*}
Adding these two estimates and taking the $p$th root, we obtain
\[
 \|B_kh\|_{L^p}\lesssim_p k^{-3/p}\|h\|_{L^2(\Sph)}.
\]
This completes the proof of \eqref{eq:B-p}.
\end{proof}

\subsection{Reverse space--time estimates after subtracting the resonance term}
\label{subsec:corrected-estimate}

We prove sufficiency in \eqref{eq:corrected-general} under
\eqref{eq:corrected-range}. Put $r=s_{p,q}$. Since
$0\le r<3/2$, it suffices to prove the estimate with $H^r$
initial data. In particular, the Sobolev norm comparison in
Proposition~\ref{prop:Sobolev} applies.

First let $f\in L^2_{\rm ac}$ with $F=\FV f$ supported in
$\{\xi:a\le|\xi|\le b\}$, where $0<a<b<\infty$. We write
\[
 e^{-itH}f-\psi\Lambda_f
 =M_1(t)f+\bigl(M_2(t)f-\psi\Lambda_f\bigr).
\]
For the plane-wave term, Theorem~\ref{thm:free} gives
\begin{align}
 \|M_1(t)f\|_{L_x^pL_t^q}
 &\lesssim\|\mathcal F^{-1}F\|_{\dot H^r}
 =\||\xi|^r F\|_{L_\xi^2}\notag\\
 &\le\|\br{\xi}^rF\|_{L_\xi^2}\lesssim_V\|f\|_{H^r}.
 \label{eq:plane-corrected}
\end{align}

For the scattered term after subtraction, make the change of
variables $E=k^2$ in \eqref{eq:B-rep}. Since
$k^2\,dk=\sqrt E\,dE/2$, we have
\[
 M_2(t)f(x)-\psi(x)\Lambda_f(t)
 =\frac1{2(2\pi)^{3/2}}\int_0^\infty
 e^{-itE}\sqrt E\,B_{\sqrt E}F_{\sqrt E}(x)\,dE.
\]
The amplitude is square integrable in $E$ for each $x$, by
\eqref{eq:B-far} and the annular support of $F$. Set
$\alpha=1/2-1/q$. Multiplication by $|\tau|^\alpha$ on the
time Fourier side multiplies this amplitude by $E^\alpha$.
Plancherel's theorem therefore gives
\begin{align}
 &\big\||D_t|^\alpha(M_2(\cdot)f(x)-\psi(x)\Lambda_f)\big\|_{L_t^2}^2
 \notag\\
 &\quad=\frac1{16\pi^2}\int_0^\infty
 E^{2\alpha+1}|B_{\sqrt E}F_{\sqrt E}(x)|^2\,dE\notag\\
 &\quad=\frac1{8\pi^2}\int_0^\infty
 k^{4\alpha+3}|B_kF_k(x)|^2\,dk.
 \label{eq:B-time}
\end{align}
For $q>2$, we apply \eqref{eq:time-Sobolev-2}. For $q=2$,
$\alpha=0$ and \eqref{eq:B-time} already gives the time norm.
Since $p>3$, Minkowski's integral inequality in $L_x^{p/2}$
is applicable. Using $4\alpha+3=5-4/q$, we obtain
\begin{align*}
 \|M_2(t)f-\psi\Lambda_f\|_{L_x^pL_t^q}^2
 &\lesssim_q
 \left\|\int_0^\infty k^{5-4/q}|B_kF_k|^2\,dk\right\|_{L_x^{p/2}}\\
 &\le C_q\int_0^\infty
 k^{5-4/q}\big\||B_kF_k|^2\big\|_{L_x^{p/2}}\,dk\\
 &=C_q\int_0^\infty k^{5-4/q}\|B_kF_k\|_{L_x^p}^2\,dk.
\end{align*}
By Lemma~\ref{lem:B}, the last integral is bounded by
\begin{align*}
 C_{p,q}\int_0^\infty k^{5-4/q-6/p}\|F_k\|_{L^2(\Sph)}^2\,dk
 &=C_{p,q}\int_0^\infty k^{2r}\|F_k\|_{L^2(\Sph)}^2k^2\,dk\\
 &=C_{p,q}\int_{\R^3}|\xi|^{2r}|F(\xi)|^2\,d\xi\\
 &\lesssim_{V,p,q}\|f\|_{H^r}^2,
\end{align*}
where the last step uses $r\ge0$ and
\eqref{eq:norm-compare}. Combining this estimate with
\eqref{eq:plane-corrected}, we have
\begin{equation}\label{eq:truncated-corrected}
 \|e^{-itH}f-\psi\Lambda_f\|_{L_x^pL_t^q}
 \lesssim\|f\|_{H^r},
\end{equation}
with a constant independent of $a$ and $b$.

At $(p,q)=(6,2)$, $r=0$. More explicitly,
\eqref{eq:B-time} and Minkowski's inequality give
\begin{align*}
 \|M_2(t)f-\psi\Lambda_f\|_{L_x^6L_t^2}^2
 &\le\frac1{8\pi^2}\int_0^\infty k^3\|B_kF_k\|_{L^6}^2\,dk\\
 &\lesssim\int_0^\infty k^3 k^{-1}\|F_k\|_{L^2(\Sph)}^2\,dk
 =\|F\|_{L_\xi^2}^2.
\end{align*}
Also $M_1(t)f=e^{it\Delta}\mathcal F^{-1}F$ satisfies the
free $L_x^6L_t^2$ estimate with $L^2$ data. Thus the bound
at this endpoint has no loss of derivatives.

\subparagraph{Passage to general initial data.}
Let $f\in H^r$ and set
\[
 f_j=\FV^*\bigl({\bf1}_{\{j^{-1}\le|\xi|\le j\}}\FV f\bigr),
 \qquad j\ge2.
\]
By dominated convergence and Proposition~\ref{prop:Sobolev},
$f_j\to\Pac(H)f$ in $H^r$, and
$\|f_j\|_{H^r}\lesssim\|f\|_{H^r}$. Applying
\eqref{eq:truncated-corrected} to $f_j-f_\ell$, we obtain
\[
 \big\|(e^{-itH}f_j-\psi\Lambda_{f_j})
 -(e^{-itH}f_\ell-\psi\Lambda_{f_\ell})\big\|_{L_x^pL_t^q}
 \lesssim\|f_j-f_\ell\|_{H^r}\longrightarrow0.
\]
Hence the corrected evolutions converge to some
$u\in L_x^pL_t^q$. To identify this limit, unitarity gives
\[
 \sup_{t\in\R}\|e^{-itH}f_j-e^{-itH}\Pac(H)f\|_{L^2}
 =\|f_j-\Pac(H)f\|_{L^2}\longrightarrow0.
\]
Since $\FV\Pac(H)f=\FV f$, the bound
\eqref{eq:lambda-infinity} also gives
\[
 \sup_{t\in\R}|\Lambda_{f_j}(t)-\Lambda_f(t)|
 \lesssim\|f_j-\Pac(H)f\|_{L^2}\longrightarrow0.
\]
As $\psi\in L^2_{\rm loc}$, these two limits show
$u=e^{-itH}\Pac(H)f-\psi\Lambda_f$ in distributions.
Passing to the limit in \eqref{eq:truncated-corrected} proves
the desired estimate at $s=r$. The case $s\ge r$ follows
from $H^s\subset H^r$. In particular, taking $r=0$, $p=6$
and $q=2$ proves \eqref{eq:endpoint} for all $f\in L^2$.

\subparagraph{Necessity of the conditions.}
If \eqref{eq:corrected-general} holds, Lemma~\ref{lem:translate}
gives the free inhomogeneous estimate and hence
\eqref{eq:corrected-range}. This completes the proof of the
equivalence in the first part of Theorem~\ref{thm:endpoint}.

\subsection{A necessary and sufficient condition on the initial data}

It remains to prove \eqref{eq:criterion}. Since
$|\psi(x)|\lesssim\br{x}^{-1}$ and $\psi\ne0$, we have
$0<\|\psi\|_{L^6}<\infty$. Thus, by \eqref{eq:endpoint},
\begin{align*}
 e^{-itH}\Pac(H)f\in L_x^6L_t^2
 &\quad\Longleftrightarrow\quad \psi(x)\Lambda_f(t)\in L_x^6L_t^2\\
 &\quad\Longleftrightarrow\quad \Lambda_f\in L_t^2.
\end{align*}
Here the second equivalence follows by taking the $L_t^2$ norm
first and then the $L_x^6$ norm.

We now compute the time Fourier transform of $\Lambda_f$.
Making the change of variables $E=k^2$ in \eqref{eq:lambda}
gives
\[
 \Lambda_f(t)=\frac{1}{i\mu\sqrt{2\pi}}
       \int_0^\infty e^{-itE}\chi(\sqrt E)a_f(\sqrt E)\,dE.
\]
By \eqref{eq:mean-bound},
\[
 \int_0^\infty|\chi(\sqrt E)a_f(\sqrt E)|\,dE
 =2\int_0^\infty k|\chi(k)a_f(k)|\,dk<\infty.
\]
Consequently, with the convention for $\mathcal F_t$ in
Section~\ref{subsec:free}, we have in the sense of tempered
distributions
\begin{equation}\label{eq:lambda-fourier}
 (\mathcal F_t\Lambda_f)(\tau)=
 \begin{cases}
 \displaystyle\frac1{i\mu}\chi(\sqrt{-\tau})a_f(\sqrt{-\tau}),
       &\tau<0,\\[4pt]
 0,    &\tau\ge0.
 \end{cases}
\end{equation}
In particular, $\Lambda_f$ belongs to $L_t^2$ if and only if
the right-hand side of \eqref{eq:lambda-fourier} belongs to
$L^2_\tau$. Indeed, if $\Lambda_f\in L_t^2$, its $L^2$ Fourier
transform agrees with \eqref{eq:lambda-fourier} in distributions.
Conversely, if the right-hand side belongs to $L^2_\tau$, its
inverse Fourier transform agrees with $\Lambda_f$.

By Plancherel's theorem, whenever either side is finite,
\begin{align}
 \|\Lambda_f\|_{L_t^2}^2
 &=\frac1{|\mu|^2}\int_{-\infty}^0
      |\chi(\sqrt{-\tau})a_f(\sqrt{-\tau})|^2\,d\tau\notag\\
 &=\frac1{|\mu|^2}\int_0^\infty
      |\chi(\sqrt E)a_f(\sqrt E)|^2\,dE\notag\\
 &=\frac2{|\mu|^2}\int_0^\infty k|\chi(k)a_f(k)|^2\,dk.
 \label{eq:lambda-norm}
\end{align}
Since $\chi=1$ on $[0,1/2]$ and $\chi=0$ on $[1,\infty)$,
it suffices to observe that
\[
 \int_{1/2}^1 k|a_f(k)|^2\,dk
 \le 2\int_{1/2}^1 k^2|a_f(k)|^2\,dk
 \le 8\pi\|f\|_{L^2}^2.
\]
Thus $\Lambda_f\in L_t^2$ if and only if
$\int_0^1 k|a_f(k)|^2\,dk<\infty$. This proves
\eqref{eq:criterion} and completes the proof of
Theorem~\ref{thm:endpoint}.

\begin{remark}
The same calculation also explains the occurrence of $q=4$
in Theorem~\ref{thm:main}. For the truncated data $f_j$ above,
multiplication by $|\tau|^{1/4}$ in \eqref{eq:lambda-fourier}
and the substitution $\tau=-k^2$ give
\[
 \big\||D_t|^{1/4}\Lambda_{f_j}\big\|_{L_t^2}^2
 =\frac2{|\mu|^2}\int_0^\infty k^2|\chi(k)a_{f_j}(k)|^2\,dk
 \lesssim\|f_j\|_{L^2}^2.
\]
Applying \eqref{eq:time-Sobolev-2} with $q=4$ and then Fatou's
lemma, we obtain
\[
 \|\Lambda_f\|_{L_t^4}\lesssim\|f\|_{L^2}.
\]
For the data $f_\varepsilon$ in \eqref{eq:low-packet}, taking
$0<\varepsilon<1/4$ gives
\[
 \Lambda_{f_\varepsilon}(t)
 =\frac{16\pi^2}{i\mu(2\pi)^{3/2}}\,\varepsilon^{1/2}
   \int_1^2 e^{-i\varepsilon^2tr^2}r\eta(r)\,dr.
\]
The integral, as a function of $\varepsilon^2t$, is the Fourier
transform of a nonzero smooth function of compact support, up to
a constant. Hence
$\|\Lambda_{f_\varepsilon}\|_{L_t^q}\sim\varepsilon^{1/2-2/q}$
for $2\le q<\infty$, whereas $\|f_\varepsilon\|_{L^2}\sim1$.
\end{remark}

\begin{remark}\label{rem:unique-profile}
For any $f$ for which the integral in \eqref{eq:criterion} is
infinite, the spatial factor in \eqref{eq:endpoint} is determined
up to a constant. Indeed, suppose that
$e^{-itH}\Pac(H)f-w(x)c(t)\in L_x^6L_t^2$ for some $w\in L^6$
and a measurable function $c$. By \eqref{eq:endpoint},
\[
 \psi(x)\Lambda_f-w(x)c\in L_t^2
 \qquad\text{for a.e. }x\in\R^3.
\]
Since $\Lambda_f\notin L_t^2$, we can fix such an $x_0$ with
$\psi(x_0)\ne0$, and necessarily $w(x_0)\ne0$. Eliminating $c$
from the relations at $x$ and $x_0$ gives
\[
 \big(w(x_0)\psi(x)-w(x)\psi(x_0)\big)\Lambda_f\in L_t^2
 \qquad\text{for a.e. }x\in\R^3.
\]
Thus $w=w(x_0)\psi/\psi(x_0)$ almost everywhere.
\end{remark}

\begin{remark}\label{rem:corrected-p3}
The estimate \eqref{eq:corrected-general} fails at $p=3$
for every $2\le q<\infty$, even for smooth, compactly supported
initial data.
Indeed, choose $f\in C_c^\infty(\R^3)$ with $\int\psi f\ne0$.
By \eqref{eq:mean-physical} and \eqref{eq:lambda-fourier},
$\Lambda_f$ is not identically zero.
We may therefore choose $\eta\in C_c^\infty(\R)$ so that
$\int_\R\Lambda_f(t)\overline{\eta(t)}\,dt=1$.

Suppose that $w=e^{-itH}\Pac(H)f-\psi\Lambda_f$ belongs
to $L_x^3L_t^q$. Integrating against $\overline\eta$ in time gives
\[
 \psi
 =\underbrace{\int_\R e^{-itH}\Pac(H)f\,\overline{\eta(t)}\,dt}_{u}
 -\underbrace{\int_\R w(\cdot,t)\overline{\eta(t)}\,dt}_{v}.
\]
By unitarity, $\|u\|_{L^2}\le\|f\|_{L^2}\|\eta\|_{L^1}$,
and H\"older's inequality gives
$\|v\|_{L^3}\le\|w\|_{L_x^3L_t^q}\|\eta\|_{L^{q'}}$,
where $1/q+1/q'=1$.
At each point either $|u|\ge|\psi|/2$ or $|v|\ge|\psi|/2$.
Thus
\[
 |\psi|^3\le 4\|\psi\|_{L^\infty}|u|^2+8|v|^3,
\]
which implies $\psi\in L^3$.
This contradicts \eqref{eq:resonance-asymptotic}, since
$\psi(x)=-\mu/(4\pi|x|)+O(|x|^{-2})$ and $\mu\ne0$.
This obstruction comes from subtracting $\psi\Lambda_f$ and
does not address \eqref{eq:target} at $p=3$.
\end{remark}

\section{Cancellation of the initial data and logarithmic growth}
\label{sec:cancellation}

We prove Corollary~\ref{cor:cancellation}. The uniformity in
$x$ and $\omega$ of Lemma~\ref{lem:low-profile} allows us to
integrate the low-energy expansion against $L^1$ data. This
gives an explicit cancellation condition and then the exact
growth of the endpoint norm on expanding time intervals.

\subsection{The spherical mean for integrable initial data}

Let $f\in L^1\cap L^2$ and $m(f)=\int\psi f$. Since
$\psi$ and $\mu$ are real, Lemma~\ref{lem:low-profile} gives
\[
 \overline{\varphi(x,k\omega)}
 =\frac{4\pi i}{\mu k}\psi(x)+O_V(1),\qquad 0<k\le k_0,
\]
uniformly in $x$ and $\omega$. Taking the integral against
$f(x)$, we obtain
\begin{equation}\label{eq:integrable-transform}
 (\FV f)(k\omega)
 =\frac{4\pi i}{(2\pi)^{3/2}\mu k}\,m(f)+O_V(\|f\|_{L^1}).
\end{equation}
We justify the integral representation for this data class.
Choose $f_n\in C_c^\infty$ with
$\|f_n-f\|_{L^1}+\|f_n-f\|_{L^2}\to0$. On each closed annulus
$a\le|\xi|\le b$, Theorem~\ref{thm:generalized} gives
$\sup_{x,\xi}|\varphi(x,\xi)|<\infty$. Therefore
\[
 \sup_{a\le|\xi|\le b}
 \left|\int\overline{\varphi(x,\xi)}(f_n(x)-f(x))\,dx\right|
 \lesssim_{a,b,V}\|f_n-f\|_{L^1}\longrightarrow0.
\]
On the other hand, $\FV f_n\to\FV f$ in $L^2_\xi$.
The two limits agree almost everywhere on the annulus.
Using the countable annuli $j^{-1}\le|\xi|\le j$ identifies
the integral with the spectral transform for almost every
$\xi\ne0$, and proves \eqref{eq:integrable-transform} in that sense.

Integrating \eqref{eq:integrable-transform} over $\Sph$ gives
\begin{equation}\label{eq:mean-physical}
 a_f(k)=\frac{16\pi^2 i}{(2\pi)^{3/2}\mu k}\,m(f)+b_f(k),
 \qquad
 \mathop{\rm ess\,sup}_{0<k<1}|b_f(k)|\lesssim_V\|f\|_{L^1}.
\end{equation}
For $0<k\le k_0$, this is the uniform remainder just obtained.
On $k_0\le k<1$, both $\varphi$ and $k^{-1}\psi$ are
uniformly bounded, so the same estimate holds after increasing
the constant. When multiplied by $\chi$, we extend $b_f$ by
zero for $k\ge1$.

\subsection{The cancellation condition at the endpoint}

If $m(f)=0$, \eqref{eq:mean-physical} gives
\[
 \int_0^1 k|a_f(k)|^2\,dk
 \lesssim_V\|f\|_{L^1}^2\int_0^1 k\,dk
 \lesssim_V\|f\|_{L^1}^2.
\]
By \eqref{eq:lambda-norm},
$\|\Lambda_f\|_{L_t^2}\lesssim_{V,\chi}\|f\|_{L^1}$. Since
$0<\|\psi\|_{L^6}<\infty$, the triangle inequality and
\eqref{eq:endpoint} imply
\begin{align*}
 \|e^{-itH}\Pac(H)f\|_{L_x^6L_t^2}
 &\le\|e^{-itH}\Pac(H)f-\psi\Lambda_f\|_{L_x^6L_t^2}
       +\|\psi\|_{L^6}\|\Lambda_f\|_{L_t^2}\\
 &\lesssim_{V,\chi}\|f\|_{L^2}+\|f\|_{L^1}.
\end{align*}
This proves \eqref{eq:physical-bound}.

If $m(f)\ne0$, put
$A_f=16\pi^2i\,m(f)/((2\pi)^{3/2}\mu)\ne0$. There exists
$k_f>0$ such that, for almost every $0<k<k_f$,
\[
 |a_f(k)|\ge\frac{|A_f|}{k}-|b_f(k)|
 \ge\frac{|A_f|}{2k}.
\]
Indeed, choose $k_f$ so that
$k_f\|b_f\|_{L^\infty(0,1)}\le |A_f|/2$.
Consequently,
\[
 \int_0^1 k|a_f(k)|^2\,dk
 \ge\frac{|A_f|^2}{4}\int_0^{\min(k_f,1)}\frac{dk}{k}
 =\infty.
\]
Theorem~\ref{thm:endpoint} now proves the converse implication
in \eqref{eq:physical-criterion}.

\subsection{The growth on finite time intervals}

Substituting \eqref{eq:mean-physical} into \eqref{eq:lambda},
the coefficient of the leading integral is
\[
 (2\pi)^{-3/2}\frac{4\pi}{i\mu}
 \frac{16\pi^2 i}{(2\pi)^{3/2}\mu}
 =\frac{64\pi^3}{(2\pi)^3\mu^2}=\frac8{\mu^2}.
\]
Thus
\begin{align}
 \Lambda_f(t)
 &=\frac{8m(f)}{\mu^2}\int_0^\infty e^{-itk^2}\chi(k)\,dk
       +r_f(t),\label{eq:lambda-leading}\\
 r_f(t)
 &=(2\pi)^{-3/2}\frac{4\pi}{i\mu}
       \int_0^\infty e^{-itk^2}\chi(k)k b_f(k)\,dk.
 \notag
\end{align}
The same change of variables and Plancherel calculation as
in \eqref{eq:lambda-norm} gives
\begin{equation}\label{eq:scalar-remainder}
 \|r_f\|_{L_t^2}^2
 =\frac2{|\mu|^2}\int_0^\infty k|\chi(k)b_f(k)|^2\,dk
 \lesssim_{V,\chi}\|f\|_{L^1}^2.
\end{equation}
In particular, no derivatives of $b_f$ are needed here.

For $t>0$, the Gaussian formula with damping $\varepsilon>0$
gives
\[
 \int_0^\infty e^{-(\varepsilon+it)k^2}\,dk
 =\frac{\sqrt\pi}{2(\varepsilon+it)^{1/2}}.
\]
Taking the square root with positive real part and letting
$\varepsilon\downarrow0$, we obtain the Fresnel integral
\[
 \int_0^\infty e^{-itk^2}\,dk
 =\frac{e^{-i\pi/4}\sqrt\pi}{2\sqrt t}.
\]
We estimate the effect of $\chi$. Since $1-\chi$ vanishes near
zero and $(1-\chi(k))/k\to0$ at infinity, integration by parts
on finite intervals followed by a limit gives
\begin{align*}
 \left|\int_0^\infty e^{-itk^2}(1-\chi(k))\,dk\right|
 &\le\frac1{2t}\int_0^\infty
 \left|\frac{d}{dk}\left(\frac{1-\chi(k)}{k}\right)\right|\,dk\\
 &\lesssim_\chi t^{-1}.
\end{align*}
The last integral is finite because its integrand vanishes
near zero and is $O(k^{-2})$ at infinity. Thus
\[
 \int_0^\infty e^{-itk^2}\chi(k)\,dk
 =\frac{e^{-i\pi/4}\sqrt\pi}{2\sqrt t}+O_\chi(t^{-1}),
 \qquad t\ge1.
\]
Since $|m(f)|\le\|\psi\|_{L^\infty}\|f\|_{L^1}$, equations
\eqref{eq:lambda-leading}--\eqref{eq:scalar-remainder} show
\begin{equation}\label{eq:lambda-fresnel}
 \left\|\Lambda_f(t)
       -\frac{4\sqrt\pi e^{-i\pi/4}}{\mu^2}m(f)t^{-1/2}
 \right\|_{L_t^2(1,\infty)}
 \lesssim_{V,\chi}\|f\|_{L^1}.
\end{equation}
Combining this with \eqref{eq:endpoint} and multiplying the
scalar remainder by $\psi\in L^6$, we obtain
\begin{align*}
 &\left\|e^{-itH}\Pac(H)f
 -\frac{4\sqrt\pi e^{-i\pi/4}}{\mu^2}m(f)\psi(x)t^{-1/2}
 \right\|_{L_x^6L_t^2(1,\infty)}\\
 &\hspace{25mm}\lesssim_{V,\chi}\|f\|_{L^2}+\|f\|_{L^1}.
\end{align*}
For the leading term, direct integration gives
\[
 \left\|\frac{4\sqrt\pi e^{-i\pi/4}}{\mu^2}
             m(f)\psi(x)t^{-1/2}\right\|_{L_x^6L_t^2(1,T)}
 =\frac{4\sqrt\pi}{|\mu|^2}|m(f)|\,\|\psi\|_{L^6}
       \left(\int_1^T\frac{dt}{t}\right)^{1/2}.
\]
The reverse triangle inequality in $L_x^6L_t^2(1,T)$ proves
\eqref{eq:log-growth}, with a constant independent of $T$.
This completes the proof of Corollary~\ref{cor:cancellation}.

\section*{Funding}

This work is supported by the National Key R\&D Program of China
(No.~2023YFA1010800) and the Natural Science Foundation of China
(Nos.~12271435).
\section*{Declaration of AI assistance}

The decay estimates for the generalized eigenfunctions and
the framework based on the decomposition of the evolution
into $M_1$ and $M_2$ were developed by the authors through
their own mathematical work.
ChatGPT was used to assist with the exposition, discuss
and refine parts of the proofs, check intermediate
calculations, and improve the English.
The authors take full responsibility for the mathematical
content and the final manuscript.

\end{document}